\documentclass[11pt]{article}
\usepackage[abbrvbib,hyperref]{arxiv-template}

\usepackage[T1]{fontenc}
\usepackage[english]{babel}

\newcommand{\alttext}[1]{}

\usepackage[thmmarks]{ntheorem}

\theoremheaderfont{\normalfont\bfseries}
\theorembodyfont{\normalfont}
\theoremseparator{.}
\theoremstyle{plain}

\newtheorem{theorem}{Theorem}[section]
\newtheorem{definition}{Definition}
\newtheorem{lemma}{Lemma}

\newtheorem{proposition}{Proposition}
\newtheorem{corollary}{Corollary}
\newtheorem{example}{Example}

\makeatletter

\newcommand{\sharetheoremcounter}[1]{%
  \expandafter\let\csname c@#1\endcsname\c@theorem
  \expandafter\let\csname the#1\endcsname\thetheorem
  \expandafter\let\csname p@#1\endcsname\p@theorem
  \expandafter\let\csname theH#1\endcsname\theHtheorem
}

\sharetheoremcounter{definition}
\sharetheoremcounter{lemma}
\sharetheoremcounter{remark}
\sharetheoremcounter{proposition}
\sharetheoremcounter{corollary}
\sharetheoremcounter{example}

\makeatother

\newcommand{\BlackBox}{%
  \begingroup
  \setlength{\fboxsep}{0pt}%
  \fbox{%
    \rule{0pt}{1.5ex}%
    \rule{1.5ex}{0pt}%
  }%
  \endgroup
}

\theoremstyle{nonumberplain}
\theoremheaderfont{\normalfont\bfseries}
\theorembodyfont{\normalfont}
\theoremsymbol{\BlackBox}
\theoremseparator{.}

\makeatletter
\renewtheoremstyle{nonumberplain}%
  {%
    \item[
      \theorem@headerfont
      \hskip.5\labelsep
      ##1%
      \theorem@separator
    ]%
  }%
  {%
    \item[
      \theorem@headerfont
      \hskip.5\labelsep
      ##1\ ##3%
      \theorem@separator
    ]%
  }
\makeatother

\newtheorem{proof}{Proof}

\usepackage{tocloft}

\newcommand{\appendixtocname}{%
  Contents of the Appendix%
}

\newlistof{appendices}{app}{\appendixtocname}

\newcommand{\appsection}[1]{%
  \section{#1}%
  \addcontentsline{app}{section}{%
    \protect\numberline{\thesection}#1%
  }%
}

\usepackage[hyperpageref]{backref}

\renewcommand*{\backref}[1]{}

\renewcommand*{\backrefalt}[4]{%
  {\small
    \ifcase #1
      (Not cited.)%
    \or
      (Cited on page~#2.)%
    \else
      (Cited on pages~#2.)%
    \fi
  }%
}

\usepackage{amsmath}
\usepackage{mathtools}
\mathtoolsset{showonlyrefs}

\usepackage{newtxtext}
\usepackage[subscriptcorrection]{newtxmath}

\usepackage{booktabs}
\usepackage{array}
\usepackage{enumitem}

\setlist[enumerate]{leftmargin=*, align=left}

\usepackage{tikz}
\usetikzlibrary{arrows.meta}

\tikzset{
  every node/.style={
    circle,
    draw,
    minimum size=9mm,
    inner sep=0pt
  },
  >=stealth,
  graph/.style={
    line width=1.5pt,
    x=11mm,
    y=-11mm,
    every node/.append style={minimum size=6mm}
  },
  aside/.style={
    draw=black!41
  }
}

\usepackage{zref-clever}
\zcsetup{rangesep={--}}
\zcRefTypeSetup{figure}{cap=true}

\makeatletter
\renewtheoremstyle{plain}%
  {\item[\hskip\labelsep \theorem@headerfont ##1\ ##2\theorem@separator]}%
  {\item[\hskip\labelsep \theorem@headerfont ##1\ ##2\ \hskip-\labelsep]%
    \def\thm@breakabletitle{%
      {\theorem@headerfont\unskip $($##3$)$\theorem@separator}\hskip\labelsep}%
    \everypar\expandafter{\the\everypar\thm@breakabletitle}}
\makeatother

\newcommand{\doop}{%
  \ensuremath{\operatorname{do}}%
}

\newcommand{\cG}{\mathcal{G}}
\newcommand{\cH}{\mathcal{H}}
\newcommand{\cS}{\mathcal{S}}
\newcommand{\cF}{\mathcal{F}}
\newcommand{\cD}{\mathcal{D}}

\newcommand{\out}[2]{#1_{\underline{#2}}}
\newcommand{\inn}[2]{#1_{\overline{#2}}}
\newcommand{\inout}[3]{#1_{\overline{#2}\,\underline{#3}}}

\newcommand{\sto}{\mathrel{\ast\!\!\rightarrow}}
\newcommand{\ots}{\mathrel{\leftarrow\!\!\ast}}

\DeclareMathOperator{\an}{an}
\DeclareMathOperator{\pa}{pa}
\DeclareMathOperator{\cov}{cov}
\DeclareMathOperator{\var}{var}
\DeclareMathOperator{\ch}{ch}
\DeclareMathOperator{\nch}{nch}

\usepackage{silence}
\usepackage[nopatch=footnote]{microtype}

\title{%
Necessary and sufficient graphical conditions for front-door
identification of interventional distributions
}

\author{
{\name Francesco Freni\textsuperscript{1}}
\and
{\name Leonard Henckel\textsuperscript{2,*}}
\and
{\name Sebastian Weichwald\textsuperscript{1,*}}
\\[0.5em]
\addr \textsuperscript{1}Department of Mathematical Sciences, University of Copenhagen, Denmark
\\
\addr \textsuperscript{2}School of Mathematics and Statistics, University College Dublin, Ireland
\\
\addr
\textsuperscript{*}Equal contribution.
}

\begin{document}
\maketitle

\begin{abstract}
We solve a long-standing open problem:
how to decide from a causal graph whether the front-door formula
identifies a causal effect. The known graphical
criteria are sufficient but not necessary, so graphs that violate
them are left undecided. We give constructive graphical conditions that are
both necessary and sufficient, and thus characterize exactly
when the formula is identifying.
\end{abstract}


\section{Introduction}\label{sec:intro}

Suppose that an investigator plans an observational study to
estimate the effect of treatments $T$ on outcomes $Y$. They must
first identify it, that is, express the interventional
distribution as a formula in the observational one, under
assumptions that can be encoded in a causal graph \citep{Pearl2009}. Graphical
criteria are a standard route: for formulas indexed by sets of
variables, they give conditions on the graph and a set under
which its formula is identifying, that is, for all causal models
of the graph, equals the interventional distribution. The
investigator may use adjustment formulas, indexed by sets of
covariates, but if they expect $T$ and $Y$ to
share unobserved causes and can measure mediators $Z$ through
which $T$ affects $Y$, they can turn to the front-door formula
\begin{align}\label{eq:fd}
  \phi_Z = \sum_z p(z \mid t) \sum_{t'} p(y \mid t', z) \, p(t').
\end{align}
It can be identifying even when no adjustment formula is, which
is why it has been applied in empirical studies
\citep{Glynn2018,Fulcher2020,Bellemare2024,Inoue2022,Piccininni2023,Wen2024}.

When designing the study, some variables may be too costly or
unethical to measure, so the investigator may ask whether some
set of the remaining, observable variables yields an identifying formula and,
if so, which one to measure \citep{Smucler2022}.
Graphical criteria can answer both questions before data are
collected. Their conditions are sufficient (or the criterion
is sound) if the formula is identifying whenever they hold,
and necessary (or the criterion is complete) if it is identifying
only when they hold. If no set of observable variables satisfies conditions
that are only sufficient, the investigator cannot tell whether
no formula is identifying or whether the conditions
are too strict. Necessary and sufficient conditions avoid this
ambiguity. They describe all sets whose formula is identifying,
so the investigator can choose among them, for instance by the
efficiency of their estimators, and they point to the parts of
the graph the formula relies on, that is, which assumptions
the investigator must defend. For adjustment formulas, the back-door
criterion (\citealp[Section~3.1]{Pearl1995}; \citealp{Maathuis2015}) gives
sufficient conditions, and the necessary and sufficient ones
that followed \citep{Shpitser2010,Perkovic2018} enabled much further
work that addresses both questions: one can construct a valid set of
observable variables with an identifying adjustment formula
whenever one exists \citep{vanderZander2019}, and choose the one with
the most efficient estimator \citep{Henckel2022,Rotnitzky2020,Smucler2022}.

For front-door formulas, by contrast, the problem has stayed open
since \citet[Section~3.2]{Pearl1995}
introduced the (classical) front-door criterion, which gives only
sufficient conditions, so both questions remain unanswered. The
lack of necessary conditions also limits recent work.
\citet{Jeong2022} and
\citet{Wienobst2024} give fast algorithms to find
mediators that satisfy the classical criterion, but when these
find none, a front-door formula may still be identifying.
\citet{Wu2026} weaken the classical conditions,
but theirs are still not necessary. \citet{Guo2026}
estimate the formula efficiently for given mediators, but
choosing the set with the most efficient estimator requires
knowing all sets whose formula is identifying.

We close this long-standing open problem,
and give necessary and sufficient conditions for the front-door
formula to be identifying, in two equivalent forms. The first
(\zcref[S]{def:reduced}) builds on \citet{Wu2026}:
it removes, one at a time, mediators whose removal
leaves the formula unchanged (\zcref[S]{lem:exact}), and checks their
two conditions on the remaining ones.
However, it describes the assumptions the formula relies
on only indirectly, through the remaining mediators, which
can depend on the order of removal. The second (\zcref[S]{def:noniter}) therefore states
its conditions on the given mediators directly, so a failing
condition shows that the formula is not identifying.
These conditions fail exactly when the
graph contains walks of specific kinds, which show why
the formula is not identifying (\zcref[S]{app:cifly}).
We show that the conditions of both criteria are necessary
and sufficient, and that the verdict of the first does
not depend on the order of removal (\zcref[S]{thm:noniter} and
\zcref[S]{cor:reduced}). The criteria also answer
the investigator's first question: from the graph alone, we can
construct in linear time a set of observable variables with an
identifying front-door formula whenever one exists
(\zcref[S]{thm:finding}, \zcref[S]{app:cifly}).

\section{Causal graphical models and the front-door formula}\label{sec:setting}

We fix basic notation here, and defer
standard graphical and causal background to \zcref[S]{app:graphs}.

\paragraph{Graphs.} Throughout, $\cG$ is an acyclic directed mixed graph over a
finite set $O$ of observed variables, or nodes, and treatments $T$, outcomes $Y$, and mediators $Z$
are disjoint subsets of $O$, with $T$ and $Y$ non-empty. We refer
to the nodes in $T \sqcup Y \sqcup Z$ as role nodes, and to the
other nodes of $\cG$ as extra nodes, which the front-door formula
does not use. We write nodes and sets of nodes as capital letters
and their values in lower case, and, for all nodes $A$, we also
write $A$ for $\{A\}$.

The graph $\cG$ has directed edges $A \to B$ and bidirected edges
$A \leftrightarrow B$, and no directed cycle that uses only directed edges.
For all $A, B \in O$, an edge has an arrowhead
at $B$ if it is $A \to B$ or $A \leftrightarrow B$. A path is a sequence of distinct
nodes in which consecutive nodes are joined by an edge of either
kind, and it is directed if all its edges are directed and
point towards its last node. An interior node $C$ of a path
is a collider if both edges of the path at $C$ have an
arrowhead there,
and a non-collider otherwise.
A node is an ancestor of another if a directed path goes from
the first to the second. Nodes are their own ancestors, and,
for all $S \subseteq O$, $\an(S)$ is the set of ancestors of
the nodes in $S$.

For all $S \subseteq O$, a path in $\cG$ is open given $S$
if all its colliders lie in
$\an(S)$ and none of its non-colliders lies in $S$,
and blocked given $S$ otherwise.
A path is open if it is open given $\emptyset$, that is,
if it has no collider, and it is blocked otherwise.
For all disjoint $A, B, S \subseteq O$, $A$ and $B$
are $m$-separated given $S$ in $\cG$,
written $A \perp B \mid S$ in $\cG$, if no path from $A$
to $B$ is open given $S$ \citep{Richardson2003}, and
we write $A \perp B$ for $A \perp B \mid \emptyset$.
For all $S \subseteq O$, the graph
$\inn{\cG}{S}$ is $\cG$ without the edges that have an arrowhead at a
node of $S$, and $\out{\cG}{S}$ is $\cG$ without the directed edges out
of $S$.

For all $W \subseteq O$, the latent projection $\Pi(\cG, W)$ is the
acyclic directed mixed graph over $W$ that contains, for all distinct
$A, B \in W$, the edge $A \to B$ if $\cG$ contains a directed path from
$A$ to $B$ whose interior nodes lie outside $W$, and the edge $A \leftrightarrow B$
if $\cG$ contains a path between $A$ and $B$ whose interior nodes lie
outside $W$, that has no collider, and that has arrowheads at both
ends \citep{Verma1990,Richardson2023}.
We say that such a path of $\cG$ yields the edge of $\Pi(\cG,W)$.
A path without interior nodes is an edge, so $\Pi(\cG,W)$
keeps the edges of $\cG$ between nodes of $W$.

\paragraph{Causal models and identification.}
A causal model of $\cG$ consists of a directed acyclic graph $\cD$ over
$O \sqcup L$, where $L$ is a finite set of latent nodes and
$\Pi(\cD, O) = \cG$, and, for all nodes $U$ of $\cD$, of a conditional
density of $U$ given its parents in $\cD$ \citep[Section~2]{Freni2026}. We
require its observational density $p$, the marginal density over $O$
of the product of these conditional densities,
to be positive. For all values $t$ of $T$, its interventional density
$p(y \mid \doop(t))$ of $Y$ under the intervention $\doop(T = t)$ is
given by the truncated factorization \citep[Section~1.3]{Pearl2009}.
The family of these densities, indexed by $t$, is the target
$Y \mid \doop(T)$. Variables can be discrete or continuous, and densities
are taken with respect to product measures on arbitrary sample spaces
(\zcref[S]{app:graphs}).
The observational density satisfies the global Markov property for
$\cG$ \citep{Richardson2003}: for all disjoint $A, B, S \subseteq O$, if
$A \perp B \mid S$ in $\cG$, then $A$ and $B$ are conditionally
independent given $S$.

For all $M \subseteq Z$, the front-door formula
$\phi_M$ with mediators $M$ is~\eqref{eq:fd} with $M$ in place of $Z$,
where, for continuous variables, the sums are integrals.
It defines a functional of the observational density,
and, for all positive densities $p$ over $O$ and
almost all $t$, we write $\llbracket \phi_M \rrbracket(p; t)$ for the
density over $Y$ that $\phi_M$ gives at $t$ when
its terms are computed from $p$; if $M$ is empty,
it is $p(y)$.

\begin{definition}[Identifying front-door formula]\label{def:identifying}
Let $M \subseteq Z$. The front-door formula $\phi_M$ is
\emph{identifying for $Y \mid \doop(T)$ in $\cG$} if, for all causal
models of $\cG$ with observational density $p$, and almost all
$t$, $\llbracket \phi_M \rrbracket(p; t) = p(\cdot \mid \doop(t))$ almost everywhere.
\end{definition}

A linear Gaussian model of $\cG$ consists of a directed acyclic
graph $\cD$ as above, and of normal
conditional densities, with
means affine in the values of the parents and with constant
variances. Its observational density is normal and positive
(\zcref[S]{app:gaussian}), as required above,
so it is a causal model of $\cG$. For all
directed acyclic graphs $\cD$ over $O \sqcup L$ with
$\Pi(\cD, O)=\cG$ and all $M \subseteq Z$, the front-door
formula $\phi_M$ is identifying for $Y \mid \doop(T)$
relative to the linear Gaussian models with graph $\cD$ if the
condition of \zcref[S]{def:identifying} holds with these models
in place of all causal models of $\cG$.

\section{The classical front-door criterion and its generalization are incomplete}\label{sec:criteria}

We first state the two known sound front-door criteria
as $m$-separations in $\cG$, and then show by example
that both are incomplete.

\begin{definition}[Classical front-door criterion; cf.\ \citealp{Pearl1995}, Theorem~2, and {\zcref[S]{app:paths}}]\label{def:pearl}
The set $Z$ satisfies the \emph{classical front-door criterion} if
\begin{enumerate}[label=(P\arabic*)]
  \item all directed paths from $T$ to $Y$ contain a node of $Z$;
  \item $T \perp Z$ in $\out{\cG}{T}$; and
  \item $Z \perp Y \mid T$ in $\out{\cG}{Z}$.
\end{enumerate}
\end{definition}

A path is a back-door path if its first edge has an
arrowhead at its first node, as in $A \leftarrow B$ or $A \leftrightarrow B$,
and a front-door path if its first edge is out of its
first node, as in $A \to B$. A path from a treatment is
proper if this treatment is its only node in $T$, and
a path from a mediator is proper if this mediator is
its only node in $Z$. For instance, in the graph
$T \to Z \to Y$, $T \leftrightarrow Y$, the treatment $T$ blocks the
back-door path $Z \leftarrow T \leftrightarrow Y$. Condition (P3) says that
the treatments block all proper back-door paths from
the mediators to the outcomes, so the inner sum of
\eqref{eq:fd}, which adjusts for the treatments, gives
the effect of the mediators on the outcomes.
Analogously, as all edges of $\out{\cG}{T}$ at
treatments have an arrowhead there, (P2) says that
no proper back-door path from a treatment to a
mediator is open (\zcref[S]{lem:paths}(a)):
treatments and mediators share no confounding,
and $p(z \mid t)$ in \eqref{eq:fd} is
$p(z \mid \doop(t))$. \citet{Wu2026} instead keep (P2)
and replace (P1) and (P3) by a single condition.

\begin{definition}[Generalized front-door criterion; cf.\ \citealp{Wu2026}, Theorem~3.5]\label{def:wr}
The set $Z$ satisfies the \emph{generalized front-door criterion} if
\begin{enumerate}[label=(G\arabic*)]
  \item $T \perp Z$ in $\out{\cG}{T}$; and
  \item $T \perp Y \mid Z$ in $\inn{\cG}{T}$.
\end{enumerate}
\end{definition}

Condition (G1) is (P2). In $\inn{\cG}{T}$, no edge has an arrowhead at a
treatment, as after an intervention on the treatments, so all paths
from a treatment start with an edge out of it. Condition (G2) thus says
that no proper front-door path from
a treatment to an outcome is open given
the mediators in $\inn{\cG}{T}$: under an intervention,
the treatments affect the
outcomes only through the mediators. In particular, (G2)
implies (P1) (cf.\ \citealp{Wu2026}, Section~3.1).
The next result
shows that (P1) and (P3) together imply (G2).
We prove both implications in \zcref[S]{app:paths-results}.

\begin{proposition}[From the classical front-door to the generalized criterion]\label{prop:fd-gfd}
If $Z$ satisfies the classical front-door criterion, then it
satisfies the generalized front-door criterion.
\end{proposition}

The converse fails, so there are sets that satisfy the generalized
criterion and violate the classical front-door criterion,
as the following example shows.

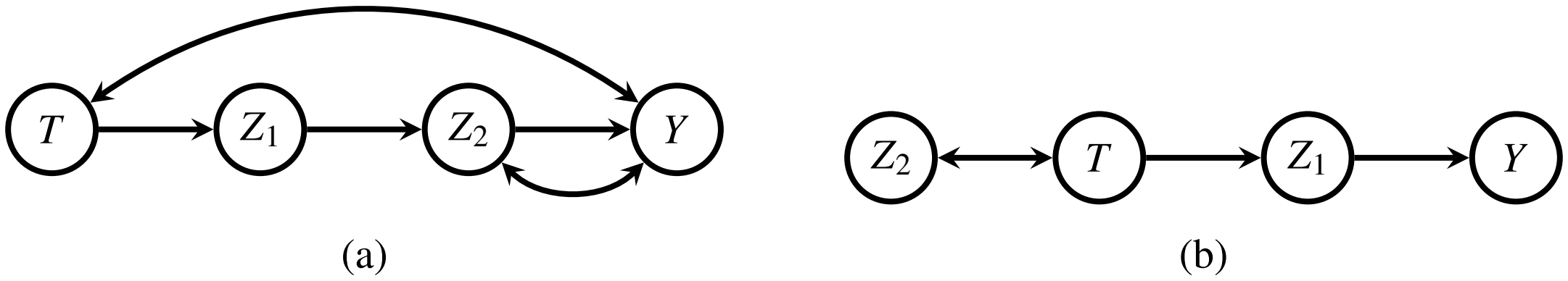
\begin{figure}[t]
  \centering
  \setlength{\tabcolsep}{5.5mm}
  \begin{tabular}{@{}cc@{}}
    \begin{tikzpicture}[graph, x=19mm, every node/.append style={minimum size=8mm},
        baseline=(current bounding box.south)]
      \node (T) at (0,0) {$T$};
      \node (Z1) at (1,0) {$Z_1$};
      \node (Z2) at (2,0) {$Z_2$};
      \node (Y) at (3,0) {$Y$};
      \draw[->] (T) -- (Z1);
      \draw[->] (Z1) -- (Z2);
      \draw[->] (Z2) -- (Y);
      \draw[<->] (Z2) to[bend right=45] (Y);
      \draw[<->] (T) to[bend left=35] (Y);
    \end{tikzpicture}
    &
    \begin{tikzpicture}[graph, x=19mm, every node/.append style={minimum size=8mm},
        baseline=(current bounding box.south)]
      \node (Z2) at (0,0) {$Z_2$};
      \node (T) at (1,0) {$T$};
      \node (Z1) at (2,0) {$Z_1$};
      \node (Y) at (3,0) {$Y$};
      \draw[<->] (Z2) -- (T);
      \draw[->] (T) -- (Z1);
      \draw[->] (Z1) -- (Y);
    \end{tikzpicture}
    \\[1mm]
    (a) & (b)
  \end{tabular}
  \caption{Two acyclic directed mixed graphs, with treatment $T$,
  outcome $Y$, and mediators $Z_1$ and $Z_2$. In (a), both mediators
  lie on the directed path from $T$ to $Y$, and $Y$ is joined to $Z_2$
  and to $T$ by bidirected edges. In (b), the mediator $Z_1$ lies on
  the directed path from $T$ to $Y$, and the mediator $Z_2$ is joined
  to $T$ by a bidirected edge.}
  \label{fig:criteria}
  \alttext{Two panels. Panel (a): four nodes in a row, from left to
  right T, Z1, Z2, and Y. Directed edges point from T to Z1, from Z1
  to Z2, and from Z2 to Y. A curved bidirected edge above the row
  connects T and Y, and a curved bidirected edge below the row
  connects Z2 and Y. Panel (b): four nodes in a row, from left to
  right Z2, T, Z1, and Y. A bidirected edge connects Z2 and T, and
  directed edges point from T to Z1 and from Z1 to Y. No other edges
  are present.}
\end{figure}

\begin{example}[The generalized criterion is strictly less restrictive]\label{ex:weaker}
Consider the graph of \zcref{fig:criteria}(a), with
$Z=\{Z_1,Z_2\}$. The edge $Z_2 \leftrightarrow Y$
is an open proper back-door path from a mediator to $Y$, so (P3) fails.
Yet (G1) holds, since all paths of $\out{\cG}{T}$ from $T$ to a mediator
have $Y$ as a collider, and (G2) holds, since all paths of
$\inn{\cG}{T}$ from $T$ to $Y$ pass through the non-collider $Z_1$.
\end{example}

Although it accepts more sets of mediators,
the generalized criterion accepts only sets
for which the front-door formula is identifying.

\begin{theorem}[Soundness; cf.\ \citealp{Wu2026}, Theorem~3.5]\label{thm:wr}
If $Z$ satisfies the generalized front-door criterion, then
$\phi_Z$ is identifying for $Y \mid \doop(T)$ in $\cG$.
\end{theorem}

We prove \zcref[S]{thm:wr} in \zcref[S]{app:soundness}, following the proof of
\citet[Theorem~3.5]{Wu2026}.
They state their conditions
over the paths of a directed acyclic graph with latent
variables, not as $m$-separations in $\cG$. Their path
conditions imply (G1) and (G2), but not conversely
(\zcref[S]{app:paths-wr}), so \zcref[S]{thm:wr} generalizes their Theorem~3.5.
Together with \zcref[S]{prop:fd-gfd}, \zcref[S]{thm:wr} also extends the
soundness result of
\citet[Theorem~2]{Pearl1995}
to several treatments and outcomes.
Yet, the following example shows that both criteria are incomplete.

\begin{example}[Neither criterion is complete]\label{ex:noncomplete}
Consider the graph of \zcref{fig:criteria}(b), with
$Z = \{Z_1, Z_2\}$. The edge
$T \leftrightarrow Z_2$ is an open proper back-door path from $T$
to a mediator, so (P2) and (G1) fail, and both criteria
reject $Z$. Yet $\phi_Z$ is identifying. Since
$Y \perp Z_2 \mid \{T, Z_1\}$ in $\cG$, the global Markov
property gives, for all causal models of $\cG$
with observational density $p$ and almost all values,
$p(y \mid t', z_1, z_2) = p(y \mid t', z_1)$.
So the inner sum of~\eqref{eq:fd} does not depend on $z_2$,
and summing out $z_2$ gives,
for almost all $t$, $\llbracket \phi_Z \rrbracket(p; t) = \llbracket \phi_{\{Z_1\}} \rrbracket(p; t)$
almost everywhere.
As $\{Z_1\}$ satisfies (G1) and (G2),
$\phi_{\{Z_1\}}$ is identifying by \zcref[S]{thm:wr}, and hence
so is $\phi_Z$.
\end{example}

\section{Necessary and sufficient conditions for the front-door formula}\label{sec:complete}

\zcref[S]{ex:noncomplete} suggests removing the mediators whose
removal leaves the formula unchanged before
checking the conditions of the generalized front-door
criterion. We give two rules that remove such
mediators (\zcref[S]{def:rules}), and use them to define the reduced
criterion (\zcref[S]{def:reduced}), which is sound
(\zcref[S]{prop:reduced-sound}). We then
give a second criterion (\zcref[S]{def:noniter}), whose
conditions apply to $Z$ directly, and show that these
are necessary for $\phi_Z$ to be identifying
(\zcref[S]{prop:necessity}), and imply the
reduced criterion (\zcref[S]{prop:sufficiency}), so that
the conditions of both criteria are necessary and sufficient
(\zcref[S]{thm:noniter} and \zcref[S]{cor:reduced}).

\begin{definition}[Removal rules]\label{def:rules}
Let $M \subseteq Z$ and $Z_0 \in M$.
\begin{enumerate}[label=(\alph*)]
  \item \emph{Rule A} removes $Z_0$ from $M$ if
    $Z_0 \perp Y \mid T \sqcup (M \setminus \{Z_0\})$ in $\cG$;
  \item \emph{Rule B} removes $Z_0$ from $M$ if
    $T \perp Z_0 \mid M \setminus \{Z_0\}$ in $\cG$.
\end{enumerate}
\end{definition}

Rule A applies if, given the treatments and the other
mediators, the outcomes do not depend on $Z_0$, and rule
B applies if, given the other mediators, $Z_0$ does not
depend on the treatments. In both cases, $Z_0$ can be
summed out of the formula, as we prove in \zcref[S]{app:soundness}.

\begin{lemma}[The rules leave the formula unchanged]\label{lem:exact}
For all $M \subseteq Z$ and $Z_0 \in M$, if rule A or rule B
removes $Z_0$ from $M$, then, for all causal models of $\cG$
with observational density $p$ and almost all $t$,
$\llbracket \phi_M \rrbracket(p; t) = \llbracket \phi_{M \setminus \{Z_0\}} \rrbracket(p; t)$
almost everywhere.
\end{lemma}

\begin{definition}[Reduction]\label{def:reduction}
A \emph{reduction} of $Z$ is a sequence
$Z = Z^{(0)} \supsetneq Z^{(1)} \supsetneq \cdots \supsetneq Z^{(m)}$
of sets such that, for all $i \in \{1, \dots, m\}$, the set $Z^{(i)}$
arises from $Z^{(i - 1)}$ by removing one node by rule A or rule B,
and such that $Z^{(m)}$ is irreducible, that is, neither rule
removes a node from it.
\end{definition}

Reductions exist, since removals must stop, and, by \zcref[S]{lem:exact},
the formula does not change along a reduction. We check the
conditions of \citet{Wu2026} on the resulting irreducible set.

\begin{definition}[Reduced criterion]\label{def:reduced}
A reduction of $Z$ satisfies the \emph{reduced criterion} if its last
set $Z^{(m)}$ satisfies conditions (G1) and (G2) of \zcref[S]{def:wr} in place
of $Z$.
\end{definition}

In \zcref[S]{ex:noncomplete}, rule A removes $Z_2$ from $\{Z_1, Z_2\}$, and the
irreducible set $\{Z_1\}$ satisfies (G1) and (G2). Mediators must be
removed one at a time: in the graph $T \to Z_1 \to Z_2 \to Y$ with
$Z = \{Z_1, Z_2\}$, rule A removes $Z_1$ and rule B removes $Z_2$,
but once one of them is removed, the other cannot be, and removing
both would leave the formula $p(y)$, which is not identifying.
So the last set of a reduction can depend on the order of removal;
here, it is $\{Z_2\}$ or $\{Z_1\}$.

Since the formula does not change along a reduction, the soundness
of the generalized front-door criterion (\zcref[S]{thm:wr}) carries over
to the reduced criterion; we prove it in \zcref[S]{app:soundness}.

\begin{proposition}[Soundness of the reduced criterion]\label{prop:reduced-sound}
If a reduction of $Z$ satisfies the reduced criterion, then
the front-door formula $\phi_Z$ is identifying for
$Y \mid \doop(T)$ in $\cG$.
\end{proposition}

We will show that the converse of \zcref[S]{prop:reduced-sound}
holds as well:
if the last set of a reduction violates (G1) or (G2),
then $\phi_Z$ is not identifying.
Since this set can depend on the order of removal, and the
conditions checked on it do not show which features of the
graph make the formula fail, we do so through a second
criterion, whose conditions apply to $Z$ directly.
These conditions refer to edges between role nodes,
so we read them on the latent projection
$\Pi(\cG) \coloneqq \Pi(\cG,T \sqcup Y \sqcup Z)$ onto the role nodes.
By \zcref[S]{lem:proj}, $m$-separations among the role nodes hold in
$\cG$, $\inn{\cG}{T}$, or $\out{\cG}{T}$ if and only if they hold in
$\Pi(\cG)$, $\inn{\Pi(\cG)}{T}$, or $\out{\Pi(\cG)}{T}$, respectively.
So we can read conditions (G1) and (G2) of \zcref[S]{def:wr} on $\Pi(\cG)$ as well.

The front-door formula allows treatments and outcomes to share
unobserved confounding, as through the edge $T \leftrightarrow Y$ in the graph
$T \to Z \to Y$, $T \leftrightarrow Y$, where $\phi_Z$ is identifying.
Like an edge $Y_0 \to T_0$ from an outcome to a treatment,
this edge has an arrowhead at the treatment.
We name these edges before introducing the criterion.

\begin{definition}[$T$-headed outcome edge]
A \emph{$T$-headed outcome edge} is an edge of $\Pi(\cG)$ between an outcome
and a treatment that has an arrowhead at the treatment, that is,
$Y_0 \to T_0$ or $Y_0 \leftrightarrow T_0$ with $Y_0 \in Y$ and $T_0 \in T$.
\end{definition}

For all nodes $A$ and $B$, we write $A \sto B$ for an
edge with an arrowhead at $B$, and $B \ots A$ for the
same edge read from $B$.
We write $T_{\ots Y}$ for the set of treatments $T_0 \in T$ such that
$\Pi(\cG)$ contains an edge $T_0 \ots Y_0$ with $Y_0 \in Y$,
that is, the treatments that are endpoints of $T$-headed outcome
edges, and $\cH$ for the graph $\Pi(\cG)$ without the $T$-headed
outcome edges.
We can now introduce a non-iterative version of the
reduced criterion.

\begin{definition}[Non-iterative criterion]\label{def:noniter}
The set $Z$ satisfies the \emph{non-iterative criterion} if
\begin{enumerate}[label=(N\arabic*)]
  \item $T \perp Y$ in $\out{\cH}{T}$;
  \item $T \perp Y \mid Z$ in $\cH$;
  \item $T_{\ots Y} \perp Z$ in $\out{\Pi(\cG)}{T}$; and
  \item $\Pi(\cG)$ contains no path $Z_0 \sto T_1 \leftrightarrow T_2 \leftrightarrow \cdots \leftrightarrow T_k \ots Y_0$
    with $Z_0 \in Z$, $T_1, \dots, T_k \in T$, $Y_0 \in Y$, and $k \geq 1$.
\end{enumerate}
\end{definition}

Conditions (N1) and (N2) concern $\cH$, the projection without
the $T$-headed outcome edges: by (N1), no proper back-door
path from a treatment to an outcome is open in $\cH$, and, by (N2), the
mediators separate the treatments from the outcomes in $\cH$.
Conditions (N3) and (N4) restrict how the $T$-headed outcome edges
interact with the mediators: by (N3), no proper back-door path
from a treatment in $T_{\ots Y}$ to a mediator
is open in $\Pi(\cG)$, and (N4) excludes those paths
of $\Pi(\cG)$ that go from a mediator to an outcome through
treatments only and on which all these treatments are colliders.
All four conditions refer to $\Pi(\cG)$, but they can
be checked on $\cG$ itself, since each of them fails if
and only if $\cG$ contains a walk of a specific kind,
which we give in \zcref[S]{prop:noniter-walks}.

In \zcref[S]{ex:noncomplete}, $\Pi(\cG) = \cG$ has no $T$-headed outcome edge, so (N3)
and (N4) hold, and $\cH = \cG$. The only back-door path from $T$ is
$T \leftrightarrow Z_2$, and $Z_1$ blocks the only path from $T$
to $Y$, $T \to Z_1 \to Y$, so (N1) and (N2) hold. Hence $Z$ satisfies
the non-iterative criterion even without removing $Z_2$.

We first show that these conditions are necessary, even
relative to linear Gaussian models.

\begin{proposition}[Necessity of the non-iterative criterion]\label{prop:necessity}
Let $\cD$ be a directed acyclic graph over $O \sqcup L$
with $\Pi(\cD, O)=\cG$.
If $\phi_Z$ is identifying relative to the linear Gaussian
models of $\cG$ with graph $\cD$, then $Z$ satisfies the
non-iterative criterion.
\end{proposition}

We prove \zcref[S]{prop:necessity} in \zcref[S]{app:necessity} by showing that, if a
condition fails, then $\Pi(\cG)$ contains a path of a specific shape,
like the graphs in \zcref[S]{ex:failures}.
As $\Pi(\cG)$ is also the
latent projection of $\cD$ onto the role nodes,
we keep only the edges
of $\cD$ that yield this path, and find a linear Gaussian model
with the resulting graph in which $\phi_Z$ does not agree
with the interventional distribution.
Setting the coefficients of the
deleted edges to zero turns this model into a linear Gaussian
model with graph $\cD$.

To show that the conditions are also sufficient, we show that they
imply the reduced criterion, which is sound (\zcref[S]{prop:reduced-sound}).
We prove the next result in \zcref[S]{app:sufficiency}.

\begin{proposition}[From the non-iterative to the reduced criterion]\label{prop:sufficiency}
If $Z$ satisfies the non-iterative criterion, then all reductions
of $Z$ satisfy the reduced criterion.
\end{proposition}

Together with \zcref[S]{prop:reduced-sound}, these propositions give
the main results of this paper.

\begin{theorem}[A sound and complete front-door criterion]\label{thm:noniter}
The front-door formula $\phi_Z$ is identifying for $Y \mid \doop(T)$
in $\cG$ if and only if $Z$ satisfies the non-iterative criterion.
\end{theorem}

\begin{corollary}[Completeness of the reduced criterion]\label{cor:reduced}
For all reductions of $Z$, the front-door formula $\phi_Z$
is identifying for $Y \mid \doop(T)$ in $\cG$ if and only if the reduction
satisfies the reduced criterion.
\end{corollary}

\begin{corollary}[Linear Gaussian models suffice]\label{cor:gauss}
For all directed acyclic graphs $\cD$ over $O \sqcup L$
with $\Pi(\cD,O)=\cG$,
the front-door formula $\phi_Z$ is identifying for
$Y \mid \doop(T)$ in $\cG$ if and only if it is identifying
for $Y \mid \doop(T)$ relative
to the linear Gaussian models with graph $\cD$.
\end{corollary}

\begin{proof}[of {\zcref[S]{thm:noniter}} and {\zcref[S]{cor:reduced,cor:gauss}}]
Let $\cD$ be a directed acyclic graph over $O \sqcup L$ with
$\Pi(\cD,O)=\cG$.
If $\phi_Z$ is identifying, then it is identifying relative to the
linear Gaussian models with graph $\cD$,
and then $Z$ satisfies the non-iterative
criterion (\zcref[S]{prop:necessity}). If $Z$ satisfies the non-iterative
criterion, then all reductions of $Z$ satisfy the reduced criterion
(\zcref[S]{prop:sufficiency}). If a reduction of $Z$ satisfies the reduced
criterion, then $\phi_Z$ is identifying (\zcref[S]{prop:reduced-sound}).
As reductions exist, these statements are all equivalent, which gives
the three results, as $\cD$ is arbitrary.
In particular, the verdict of the reduced criterion
does not depend on the order of removal.
\end{proof}

By \zcref[S]{thm:noniter}, whether $\phi_Z$ is identifying depends
on $\cG$ only through $\Pi(\cG)$, and, by \zcref[S]{cor:gauss}, whether
it is identifying relative to the linear Gaussian models
with a given graph $\cD$ depends on $\cD$ only through $\Pi(\cG)$.
The latter is not clear a priori, since these models can impose
constraints on the covariance matrix of the role nodes that
$\Pi(\cG)$ does not encode.

\zcref[S]{thm:noniter} also shows which conditions of the criteria in
\zcref[S]{def:pearl,def:wr} are necessary
for $\phi_Z$ to be identifying.
As $\inn{\Pi(\cG)}{T}$ has no edge with an arrowhead at a treatment,
it has no $T$-headed outcome edge, so it
is a subgraph of $\cH$, and, as deleting
edges preserves $m$-separations (\zcref[S]{app:graphs}), (N2) implies
(G2). So (G2) is necessary (cf.\ \citealp{Wu2026}, Theorem~3.6,
and \zcref[S]{app:paths-results}), and hence so is (P1), which is implied by (G2).
Condition (P3) is not necessary, since it fails in \zcref[S]{ex:weaker}
although $\phi_Z$ is identifying.
Condition (N3) requires (G1) only for the
treatments in $T_{\ots Y}$: since (G1) can be read on $\Pi(\cG)$,
it implies (N3), and the two coincide if $T=T_{\ots Y}$.
So (G1), which is (P2), is necessary if $T=T_{\ots Y}$,
but otherwise it can fail although
$\phi_Z$ is identifying, as in \zcref[S]{ex:noncomplete}.

In \zcref[S]{app:cifly}, using the CIfly framework \citep{Wienobst2025},
we show that the non-iterative criterion, and
hence the reduced criterion, can be checked in time
linear in the number of nodes and edges in $\cG$, and that a reduction can
be computed in polynomial time. We can also decide
in linear time whether there exists a set of mediators yielding
an identifying front-door formula. Call a node
$V \in O \setminus (T \sqcup Y)$ forbidden if $\{V\}$, in place of $Z$,
violates (N1), (N3), or (N4), and let $F$ be the set of forbidden
nodes. A set of mediators satisfies (N1), (N3), and (N4) if and
only if it contains no forbidden node (\zcref[S]{lem:forbidden}), and (N2)
is an $m$-separation. Like the complete criterion for adjustment, which
also consists of a forbidden-set condition and an
$m$-separation condition and lets one construct
a valid adjustment set whenever one exists
\citep{vanderZander2019,Perkovic2018},
our complete criterion lets us construct a set of
mediators that yields an identifying formula
whenever one exists; we prove it in \zcref[S]{app:finding}.

\begin{theorem}[A constructive set of mediators]\label{thm:finding}
Let $R \subseteq O \setminus (T \sqcup Y)$ and
$Z_R \coloneqq (\an(T \sqcup Y) \cap R) \setminus F$. Then
$\phi_{Z_R}$ is identifying for $Y \mid \doop(T)$ in $\cG$ if
and only if there exists $M \subseteq R$ such that $\phi_M$ is.
Moreover, $Z_R$ can be computed, and whether $\phi_{Z_R}$ is
identifying decided, in time linear in the number of nodes and edges in $\cG$.
\end{theorem}

\section{Discussion and outlook}\label{sec:discussion}

We have fully characterized the sets of mediators for which the
front-door formula is identifying, in two equivalent forms, which
reduce to reachability problems in the graph and can be
checked efficiently (\zcref[S]{app:cifly}). We can also find a set
satisfying our necessary and sufficient criteria whenever one
exists (\zcref[S]{thm:finding}).

We found these criteria by exploring graphs with the gateway
test of \citet{Freni2026}, which decides,
almost surely, whether a formula is identifying relative
to linear Gaussian models. Our results also partially answer
their question whether identification relative to a parametric
family implies identification in all causal models of the
graph. In general, parametric assumptions can identify effects
that the graph alone does not, as with instrumental variables
in linear models \citep[Section~3.5]{Pearl2009}.
For front-door formulas, however, identification relative to
linear Gaussian models does imply identification (\zcref[S]{cor:gauss}),
as our proof of necessity constructs its counterexamples among
these models. So, for front-door formulas, the restriction of
the gateway test loses nothing, while other formulas need their own
argument.

\section*{Declaration of the use of generative AI and
AI-assisted technologies}
During the preparation of this work, the authors used AI tools
to help set up the exploratory experiments behind the
proposed criteria, draft proofs, design graphical examples,
and proofread the text. The narrative, structure, and presentation
of the manuscript, including how the proofs are presented
and how the criteria connect, were conceived and developed by
the authors, who reviewed and revised all AI-assisted
outputs and take full responsibility for the content of this manuscript.

\section*{Acknowledgments}
FF and SW were supported by a research grant 
(0069071) from Novo Nordisk Fonden. This research was supported
by the Pioneer Centre for AI, DNRF grant number P1.

\bibliography{paper-ref}
\newpage

\appendix
\counterwithin{equation}{section}
\clearpage
\addcontentsline{toc}{section}{Appendix}
\listofappendices
\vskip 0.75in
\renewcommand{\theequation}{\thesection.\arabic{equation}}

\appsection{Graphs and causal models}\label{app:graphs}

We first recall the graphical notions and results that the proofs use,
and end with background on causal models. Until then,
$\cG$ is an acyclic directed mixed graph over a finite set
$V$, not necessarily that of \zcref[S]{sec:setting}.

\paragraph{Graphs.}
An acyclic directed mixed graph $\cG$ over $V$
has directed edges $A \to B$ and bidirected edges $A \leftrightarrow B$
between distinct nodes $A, B \in V$, with at most one directed
and at most one bidirected edge between two nodes, and no
directed cycle (using directed edges).
If $A \to B$, then $A$ is a parent of $B$,
and $B$ a child of $A$. The edge $A \to B$ has a tail at
$A$ and an arrowhead at $B$, and $A \leftrightarrow B$ has arrowheads
at both ends. A walk from $V_0$ to $V_n$ is a sequence
$(V_0, e_1, V_1, \dots, e_n, V_n)$, with $n \geq 0$, of nodes and
edges such that, for all $i \in \{1, \dots, n\}$, $e_i$ is
an edge between $V_{i-1}$ and $V_i$; we usually list only
its nodes. It is a path if its nodes are distinct, directed
if, for all $i \in \{1, \dots, n\}$, $e_i$ is $V_{i-1} \to V_i$,
and a directed path if it is both. A node
$A$ is an ancestor of $B$ if some directed path goes from
$A$ to $B$. For all $i \in \{1, \dots, n-1\}$, $V_i$ is an interior
node of the walk, which is a collider if $e_i$ and $e_{i+1}$
have arrowheads at $V_i$, and a non-collider otherwise.
If $e_i$ has an arrowhead at $V_i$ and $V_i$ is
a non-collider, then $e_{i+1}$ has a tail at $V_i$, that
is, $e_{i+1}$ is $V_i \to V_{i+1}$. Hence, a walk without
collider whose first edge has a tail at its first node
is a directed walk, and, by acyclicity, a directed path.

The notions of \zcref[S]{sec:setting,sec:criteria}
extend from paths to walks.
A walk with at least one edge is a back-door walk
if its first edge has an arrowhead at its first node.
Let $R \subseteq V$. A walk from a node of $R$ is
proper with respect to $R$ if this node is its only
occurrence of a node of $R$; with $R=T$ or $R=Z$, this
extends the definition of \zcref[S]{sec:criteria} to walks.
In $\out{\cG}{R}$, all edges at nodes of $R$
have an arrowhead there, and in $\inn{\cG}{R}$ none has.
So a path from a node of $R$ to a node outside $R$ is
a proper back-door path of $\cG$ if and only if it
is a proper path of $\out{\cG}{R}$, and a proper
front-door path of $\cG$ if and only if it is a proper
path of $\inn{\cG}{R}$.
For all disjoint $A, S \subseteq V \setminus R$,
the part of a path from a node of $R$
to $A$ that starts at its last node in $R$ is
proper, and it is open given $S$ if the path is.
Hence, $R \perp A \mid S$ holds in $\out{\cG}{R}$ if and only
if no proper back-door path from a node of $R$ to $A$ is open
given $S$ in $\out{\cG}{R}$, and in $\inn{\cG}{R}$ if and only if
no proper front-door path from a node of $R$ to $A$ is open given
$S$ in $\inn{\cG}{R}$.

Like a path, a walk is open if it has no collider.
Given a set, however, walks use a different notion.
For all $S \subseteq V$, a walk is connecting given $S$ if all
its colliders lie in $S$ and none of its non-colliders does. In
particular, a walk is connecting given $\emptyset$ if and only if
it is open. Since $S \subseteq \an(S)$, a path that,
seen as a walk, is connecting
given $S$ is also open given $S$, but not conversely. For
instance, if $\cG$ has the edges $A \to C \leftarrow B$ and $C \to D$, the
path $A \to C \leftarrow B$ is open given $D$ but not connecting given
$D$. A walk, however, may repeat nodes, and the walk
$A \to C \to D \leftarrow C \leftarrow B$ is connecting given $D$, as it goes from $C$
down to $D$ and back, so that both occurrences of $C$ are
non-colliders and its only collider is $D$. So $A$ and $B$
are joined both by a path that is open given $D$ and by a walk
that is connecting given $D$. The following lemma shows that
this holds in general, so the two notions give the same
$m$-separations.

\begin{lemma}[$m$-separation on walks; \citealp{Lauritzen2018}, Lemma~2]\label{lem:walks}
  For all disjoint $A, B, S \subseteq V$, some path from $A$ to
  $B$ is open given $S$ if and only if some walk from $A$ to $B$
  is connecting given $S$. Equivalently, $A \perp B \mid S$ in
  $\cG$ if and only if no walk from $A$ to $B$ is connecting
  given $S$.
\end{lemma}

\citet{Lauritzen2018} state \zcref[S]{lem:walks} for summary
graphs, and note that acyclic directed mixed graphs are summary
graphs without undirected edges.

Connecting walks are easier to use than paths. First, whether a
walk is connecting given $S$ depends only on its edges and
on $S$, so it does not change when edges not on the walk are deleted.
In particular, a walk that is connecting given $S$ after deleting
edges is connecting given $S$ before doing so, and, by \zcref[S]{lem:walks},
deleting edges preserves $m$-separations.
By contrast, whether a path is open given $S$ depends on $\an(S)$,
and therefore on edges that are not on the path. For instance,
deleting $C \to D$ from the graph of the example above keeps both
edges of the path $A \to C \leftarrow B$, but $C$ is then no longer an
ancestor of $D$, and the path is not open given $D$.
Second, joining two walks gives a walk, whose colliders and
non-colliders are those of the two walks and the node where they
meet, whereas joining two paths need not give a path. The proofs mostly
use paths, and switch to walks where edges are deleted or paths
are joined.

The following lemma shows that all acyclic directed mixed graphs
are latent projections of directed acyclic graphs, and that
projecting such a directed acyclic graph first onto $V$ and then
onto a subset $W$ of $V$ gives its projection onto $W$. It also
shows that latent projection preserves $m$-separations and
ancestral relations among the nodes kept, and commutes with
removing the edges at these nodes.

\begin{lemma}[Separation, ancestry, and edge removal under latent projection]\label{lem:proj}
For all $W \subseteq V$ and $R \subseteq W$:
\begin{enumerate}[label=(\alph*)]
  \item some directed acyclic graph $\cD$ over $V \sqcup L$, for a
    finite set $L$ of latent nodes, satisfies $\Pi(\cD, V)=\cG$,
    and, for all such graphs $\cD$, $\Pi(\cD,W)=\Pi(\cG,W)$;
  \item for all disjoint $A,B,S \subseteq W$, $A \perp B \mid S$ in $\cG$
    if and only if $A \perp B \mid S$ in $\Pi(\cG, W)$;
  \item $\out{\Pi(\cG, W)}{R}=\Pi(\out{\cG}{R}, W)$ and $\inn{\Pi(\cG, W)}{R}=\Pi(\inn{\cG}{R}, W)$; and
  \item for all $A,B \in W$, $A$ is an ancestor of $B$ in $\cG$ if and only if
    $A$ is an ancestor of $B$ in $\Pi(\cG, W)$.
\end{enumerate}
\end{lemma}

\begin{proof}
We prove the four claims separately.

\paragraph{Proof of (a).}
Replacing, for all bidirected edges $e=A \leftrightarrow B$ of $\cG$, the edge $e$
by a latent node $L_e$ and the edges $L_e \to A$ and $L_e \to B$ gives a
directed acyclic graph $\cD$ over $V \sqcup L$, where $L$ is the set
of these latent nodes \citep[Section~6.1]{Richardson2002}.
The paths of $\cD$ with endpoints in $V$ and latent interior nodes
are the directed edges of $\cG$ and the paths
$A \leftarrow L_e \to B$, so $\Pi(\cD,V)=\cG$.
For all such graphs $\cD$, projecting $\cD$ first onto $V$ and then
onto $W$ gives its projection onto $W$
\citep[Proposition~5.8]{Bongers2021}, so
$\Pi(\cD,W)=\Pi(\Pi(\cD,V),W)=\Pi(\cG,W)$.

\paragraph{Proof of (b).}
Claim (b) is Lemma D.1 of \citet{Richardson2023},
who state it more generally for graphs with fixed nodes.

\paragraph{Proof of (c).}
Both sides of each identity are graphs over $W$, so it suffices
to show that they have the same edges.
Let $A, B \in W$ be distinct, and let $e$ be an edge $A \to B$ or
$A \leftrightarrow B$. A path of $\cG$ that gives $e$ in the definition of
$\Pi(\cG, W)$ has the same tails and arrowheads at $A$ and $B$ as $e$,
and its interior nodes lie outside $W$, hence outside $R$. So the path
has an edge with a tail at a node of $R$, that is, a directed edge out
of $R$, if and only if $e$ has a tail at a node of $R$, and an edge
with an arrowhead at a node of $R$ if and only if $e$ has an arrowhead
at a node of $R$. Hence $e$ lies in $\Pi(\out{\cG}{R}, W)$, that is, some
path of $\cG$ that gives $e$ lies in $\out{\cG}{R}$, if and only if $e$
lies in $\Pi(\cG, W)$ and has no tail at a node of $R$, that is, if and
only if $e$ lies in $\out{\Pi(\cG, W)}{R}$. With arrowheads in place of
tails, the same argument gives the second identity.

\paragraph{Proof of (d).}
Claim (d) follows from the definition of latent projection
\citep[Remark~2.2.11]{Forre2017}.
If $\cG$ contains a directed path from $A$ to $B$, its nodes in $W$ cut
it into directed paths whose interior nodes lie outside $W$. These give
directed edges of $\Pi(\cG, W)$ that form a directed path from $A$ to
$B$. Conversely, the edges of a directed path of $\Pi(\cG, W)$ from $A$
to $B$ come from directed paths of $\cG$, so $A$ is an ancestor of $B$
in $\cG$, as being an ancestor is transitive.
This concludes the proof of \zcref[S]{lem:proj}.
\end{proof}

Next, we describe the paths that violate separations
such as those in \zcref[S]{def:pearl,def:wr,def:noniter}.

\begin{lemma}[Paths that violate separation conditions]\label{lem:paths}
Let $T \subseteq V$.
\begin{enumerate}[label=(\alph*)]
  \item For all $T' \subseteq T$ and $A \subseteq V \setminus T$, the following
    are equivalent: $T' \perp A$ in $\out{\cG}{T}$; no back-door path from a
    node of $T'$ to $A$ that is proper with respect to $T$
    is open; and no back-door walk from a node of $T'$
    to $A$ that is proper with respect to $T$ is open.
  \item Suppose that $V$ is the union of disjoint sets $T$, $Z$, and $Y$.
    Then, $T \perp Y \mid Z$ fails in $\inn{\cG}{T}$ if and only if
    $\cG$ contains an edge $T_0 \to Y_0$ or a path
    $T_0 \to Z_1 \leftrightarrow \cdots \leftrightarrow Z_k \ots Y_0$,
    with $T_0 \in T$, $Z_1, \dots, Z_k \in Z$, $Y_0 \in Y$, and $k \geq 1$.
\end{enumerate}
\end{lemma}

\begin{proof}
Both claims follow directly from the definitions. In (a), all
edges of $\out{\cG}{T}$ at nodes of $T$ have an arrowhead there, so a
node of $T$ inside a path or walk of $\out{\cG}{T}$ is a collider,
which an open path or walk does not have. As $A$ is disjoint from
$T$, the open paths and walks of $\out{\cG}{T}$ from a node of $T'$
to $A$ thus meet $T$ only at their first node, and they are exactly
the open proper back-door paths and walks of $\cG$ from a node of $T'$ to
$A$. Claim (a) then follows from the definition of $m$-separation
and \zcref[S]{lem:walks}. In (b), if a path of $\inn{\cG}{T}$ from $T$ to $Y$ is
open given $Z$, its part from its last treatment before its first
outcome to this outcome has its interior nodes in $Z$, so they are
colliders, and its first edge is out of the treatment, as
$\inn{\cG}{T}$ has no arrowhead at a treatment. Conversely, the edges
and paths of (b) lie in $\inn{\cG}{T}$ and are open given $Z$.
\end{proof}

Finally, we introduce properties of $m$-separation that we will
use in \zcref[S]{app:sufficiency}. They are known for $d$-separation in
directed acyclic graphs \citep[Theorems~11 and~12]{Pearl1988},
and carry over to acyclic directed mixed graphs by latent projection.

\begin{lemma}[Properties of $m$-separation]\label{lem:properties}
For all pairwise disjoint $I, J, R, S \subseteq V$ and nodes
$U \in V \setminus (I \sqcup J \sqcup S)$, the following hold in $\cG$:
\begin{enumerate}[label=(\alph*)]
  \item (decomposition and weak union)
    $I \perp J \sqcup R \mid S$ implies $I \perp J \mid S$
    and $I \perp J \mid S \sqcup R$;
  \item (contraction) $I \perp J \mid S$ and $I \perp R \mid S \sqcup J$
    imply $I \perp J \sqcup R \mid S$;
  \item (intersection) $I \perp J \mid S \sqcup R$ and $I \perp R \mid S \sqcup J$
    imply $I \perp J \sqcup R \mid S$; and
  \item (weak transitivity) $I \perp J \mid S$ and $I \perp J \mid S \sqcup \{U\}$
    imply $I \perp U \mid S$ or $U \perp J \mid S$.
\end{enumerate}
\end{lemma}

\begin{proof}
By \zcref[S]{lem:proj}(a), some directed acyclic graph $\cD$ over $V \sqcup L$,
for a finite set $L$ of latent nodes, satisfies $\Pi(\cD,V)=\cG$, and,
by \citet[Proposition~1]{Richardson2023},
$m$-separation among the nodes of $V$ in $\cG$ is $d$-separation in
$\cD$. In directed acyclic graphs, $d$-separation satisfies (a)--(d)
\citep[Theorems~11 and~12]{Pearl1988}, so these properties hold in $\cG$.
\end{proof}

\paragraph{Causal models.}
We return to the setting of \zcref[S]{sec:setting}. For all nodes $X$, observed
or latent, $X$ takes values in a measurable space $\mathcal{X}_X$ with
a $\sigma$-finite measure $\mu_X$, and, for all sets $A$ of nodes,
densities over $A$ are taken with respect to the product measure
$\mu_A$ on $\mathcal{X}_A=\prod_{X \in A}\mathcal{X}_X$. For all values $x$ of
$O \sqcup L$ and sets $A$ of nodes, we write $x_A$ for the value of
$A$ in $x$, and, for disjoint sets $A$ and $B$, we identify
$x_{A \sqcup B}$ with $(x_A, x_B)$. Consider a causal model of $\cG$
with graph $\cD$ over $O \sqcup L$, and, for all $X \in O \sqcup L$,
let $q_{X \mid \pa(X)}$ be the conditional density of $X$ given the
set $\pa(X)$ of its parents in $\cD$. The joint density $q$ of the model
over $O \sqcup L$ is the product of these conditional densities,
that is, for all values $x$ of $O \sqcup L$,
\[
  q(x) = \prod_{X \in O \sqcup L} q_{X \mid \pa(X)}(x_X \mid x_{\pa(X)}),
\]
and the observational density $p$ is its marginal over $O$, that is,
for all values $x_O$ of $O$,
\[
  p(x_O) = \int_{\mathcal{X}_L} q(x_O, x_L) \,\mathrm{d}\mu_L(x_L).
\]
For all values $t$ of $T$, the truncated factorization
\citep[Section~1.3]{Pearl2009} gives the joint density
under $\doop(T=t)$ of the nodes other than the treatments: it deletes
the factors of the treatments from $q$ and evaluates the remaining
factors at $T = t$. Writing $N = (O \setminus (T \sqcup Y)) \sqcup L$
for the set of nodes that are neither treatments nor outcomes, so that
the nodes other than the treatments are those of $Y \sqcup N$, this
gives, for all values $t$ of $T$ and $x$ of $O \sqcup L$ with
$x_T = t$,
\[
  q(x_Y, x_N \mid \doop(t)) = \prod_{X \in Y \sqcup N}
  q_{X \mid \pa(X)}(x_X \mid x_{\pa(X)}).
\]
The interventional density is the marginal of this joint density over
$Y$, that is, for all values $t$ of $T$ and $x_Y$ of $Y$,
\[
  p(x_Y \mid \doop(t)) = \int_{\mathcal{X}_N} q(x_Y, x_N \mid \doop(t))
  \,\mathrm{d}\mu_N(x_N).
\]
The joint density satisfies the global Markov property for $\cD$
\citep{Lauritzen1996}, and, by
\citet[Proposition~1]{Richardson2023},
$d$-separation among the nodes of $O$ in $\cD$ is $m$-separation
in $\cG=\Pi(\cD, O)$. So $p$ satisfies the global Markov property for $\cG$.

\appsection{Path and separation forms of the two criteria}\label{app:paths}

\subsection{The classical front-door criterion over paths}\label{app:paths-pearl}

\citet{Pearl1995} states the classical
front-door criterion over the paths of a directed
acyclic graph with latent variables,
whereas \zcref[S]{def:pearl} states it as $m$-separations in $\cG$.
To compare the two definitions, we fix throughout a directed
acyclic graph $\cD$ over $O \sqcup L$, for
a finite set $L$ of latent nodes, with $\Pi(\cD, O)=\cG$.
Paths of $\cD$ are open or blocked as in \zcref[S]{sec:setting},
with ancestors taken in $\cD$, and back-door, front-door,
and proper paths of $\cD$ are defined as in \zcref[S]{sec:criteria}.
Pearl's conditions then read as follows.

\begin{definition}[Classical front-door criterion over paths; cf.\ \citealp{Pearl1995}, Theorem~2, and \citealp{Pearl2009}, Definition~3.3.3]\label{def:pearl-paths}
The set $Z$ satisfies the \emph{classical front-door criterion over the paths of $\cD$} if
\begin{enumerate}[label=(P\arabic*$'$)]
  \item all directed paths of $\cD$ from $T$ to $Y$ contain a node of $Z$;
  \item no proper back-door path of $\cD$ from a treatment to a mediator is open; and
  \item no proper back-door path of $\cD$ from a mediator to an outcome is open given $T$.
\end{enumerate}
\end{definition}

Pearl states the classical front-door
criterion only for a single treatment and a
single outcome, and \zcref[S]{def:pearl-paths} extends it to
several treatments and outcomes. \zcref[S]{def:pearl} replaces (P2$'$) and (P3$'$)
by the separations that Pearl checks when deriving the
formula by the do-calculus \citep[Section~4.4]{Pearl1995}.
The next result shows that the two forms agree.

\begin{proposition}[The path and separation forms agree]\label{prop:pearl-paths}
Condition (P1$'$) is equivalent to (P1), (P2$'$) to (P2), and
(P3$'$) to (P3). In particular, $Z$ satisfies the classical front-door
criterion over the paths of $\cD$ (\zcref[S]{def:pearl-paths})
if and only if it satisfies the classical front-door criterion (\zcref[S]{def:pearl}).
\end{proposition}

\begin{proof}
To show that (P1) implies (P1$'$), suppose that (P1$'$) fails, so that
some directed path of $\cD$ from $T$ to $Y$ avoids $Z$. Cut at its
nodes in $O$, this path gives directed edges of $\cG$ that form a
directed path of $\cG$ from $T$ to $Y$ avoiding $Z$, as in the proof of
\zcref[S]{lem:proj}(d), so (P1) fails. To show that (P1$'$) implies (P1),
suppose that (P1) fails, so that some directed path of $\cG$ from $T$
to $Y$ avoids $Z$. Its edges come from directed paths of $\cD$ whose
interior nodes are latent, and these form a directed walk of $\cD$
from $T$ to $Y$ avoiding $Z$, which, by acyclicity, is a directed path
(\zcref[S]{app:graphs}), so (P1$'$) fails.

As for the second condition, by \zcref[S]{lem:paths}(a), (P2$'$) holds if and
only if $T \perp Z$ in $\out{\cD}{T}$, and, by \zcref[S]{lem:proj}(b) and (c),
this holds if and only if $T \perp Z$ in $\out{\cG}{T}$, which is (P2).

By \zcref[S]{lem:proj}(b) and (c), (P3) holds if and only if $Z \perp Y \mid T$
in $\out{\cD}{Z}$. To show that (P3$'$) implies (P3), suppose that (P3) fails.
Then, some proper back-door path of $\out{\cD}{Z}$ from a mediator to an outcome
is open given $T$. This path is a proper back-door path of $\cD$ as well,
and it is open given $T$ in $\cD$, since ancestors in $\out{\cD}{Z}$
are ancestors in $\cD$. So (P3$'$) fails.

To show that (P3) implies (P3$'$), suppose that (P3$'$) fails, and let
$\pi$ be a proper back-door path of $\cD$ from a mediator to an outcome that is
open given $T$.
The colliders of $\pi$ outside $T$ lie in $\an(T)$, as $\pi$ is
open given $T$, but the directed paths that make them ancestors
of $T$ may pass through mediators, and these paths are cut
in $\out{\cD}{Z}$. So $\pi$ itself need not be open given $T$
in $\out{\cD}{Z}$. Instead, for all such colliders $C$,
we insert at $C$ a detour down a directed
path of $\cD$ from $C$ that meets $T$ only at its last node, and back,
so that the detour turns back at a collider in $T$, and its other
nodes, including both occurrences of $C$, are non-colliders outside
$T$. The result is a walk $\omega$ of $\cD$ from a mediator to
an outcome that is connecting given $T$.
Let $Z_0$ be the last node of $\omega$ in $Z$,
and $\omega'$ the part of $\omega$
from there on. The first edge of $\omega'$ has an arrowhead at $Z_0$.
Indeed, as $\pi$ is proper, its only mediator is its first node, and
the detours turn back at nodes of $T$, so $\omega'$ starts at the first
node of $\omega$ or inside a detour.
In the first case, its first edge is
that of the back-door path $\pi$. In the second, $\omega'$ starts on the
way back, as every mediator on the way down is met again on the way
back, and it goes from $Z_0$ to its parent on the directed path.
As $\omega'$ meets $Z$ only at its first node, it has no edge
out of $Z$, so it is a walk of $\out{\cD}{Z}$ from a mediator
to an outcome. Its interior nodes are as on $\omega$,
so it is connecting given $T$, and, by
\zcref[S]{lem:walks}, $Z \perp Y \mid T$ fails in $\out{\cD}{Z}$, so (P3) fails.
This completes the proof of \zcref[S]{prop:pearl-paths}.
\end{proof}

\zcref[S]{prop:pearl-paths} relies on (P2$'$) and (P3$'$) being about
proper back-door paths. Read with all back-door paths,
which may pass through other nodes of the set they
start from, they become strictly
stronger than (P2) and (P3), as the following example shows.

\begin{example}[Back-door paths that are not proper]\label{ex:paths-through}
Read (P2$'$) and (P3$'$) with all back-door paths, as
\citet[Definition~2.3]{Wu2026} do.
In the graph $T_1 \leftarrow T_2 \to Z \to Y$ of
\citet[Example~3.3]{Wu2026}, with
$T = \{T_1, T_2\}$, the back-door path $T_1 \leftarrow T_2 \to Z$
starts with an arrowhead at $T_1$ and passes through
$T_2$, so it is not proper.
It has no collider, so it is open, and
(P2$'$) read in this way fails, although (P2) holds.
Accordingly, \citet{Wu2026}
note that $Z$ violates the second
condition of Pearl's criterion.
Similarly, in the graph $T \to Z_1$, $T \to Z_2 \to Y$,
$Z_1 \leftarrow U \to Z_2$, with $Z = \{Z_1, Z_2\}$ and a
latent node $U$, the back-door path
$Z_1 \leftarrow U \to Z_2 \to Y$ passes
through $Z_2$, so it is not proper. It is open
given $T$, so (P3$'$) read in this way fails,
although (P3) holds.
In both graphs, (P1)--(P3), (G1), and (G2) hold, so, by \zcref[S]{thm:wr},
$\phi_Z$ is identifying.
\end{example}

\subsection{The generalized front-door criterion over paths}\label{app:paths-wr}

\citet[Theorem~3.5]{Wu2026} prove
that their criterion is sound for a directed acyclic graph with latent
variables, and state its two conditions in terms of the paths
of this graph, with back-door, front-door, and proper
paths from treatments as in \zcref[S]{sec:criteria}
\citep[Definitions~2.3 and~3.4]{Wu2026}. Their
conditions read as follows.

\begin{definition}[Generalized front-door criterion over paths; cf.\ \citealp{Wu2026}, Theorem~3.5]\label{def:wr-paths}
The set $Z$ satisfies the \emph{generalized front-door criterion over the
paths of $\cD$} if
\begin{enumerate}[label=(G\arabic*$'$)]
  \item no back-door path of $\cD$ from a treatment to a mediator is open; and
  \item no proper front-door path of $\cD$ from a treatment to an outcome is open given
    $Z$.
\end{enumerate}
\end{definition}

Condition (G1$'$) is (P2$'$) read with all back-door paths,
not only the proper ones,
whereas (G1) is (P2). Conditions (G2$'$) and
(G2) concern the same proper front-door paths,
but open different
colliders: (G2$'$) those that are ancestors of $Z$ in $\cD$,
and (G2), which by \zcref[S]{lem:proj} is $T \perp Y \mid Z$ in $\inn{\cD}{T}$,
those that are ancestors of $Z$ in $\inn{\cD}{T}$.
In both cases, more paths count as open in the path form.
The next result shows that the conditions of \zcref[S]{def:wr-paths}
imply those of \zcref[S]{def:wr}.

\begin{proposition}[The path form implies the separation form]\label{prop:wr-paths}
Condition (G1$'$) implies (G1), and (G2$'$) implies (G2). In particular, if $Z$
satisfies the generalized front-door criterion over the paths of $\cD$
(\zcref[S]{def:wr-paths}), then it satisfies the generalized front-door
criterion (\zcref[S]{def:wr}).
\end{proposition}

\begin{proof}
By \zcref[S]{lem:proj}, (G1) and (G2) hold if and only if $T \perp Z$ in
$\out{\cD}{T}$ and $T \perp Y \mid Z$ in $\inn{\cD}{T}$. Suppose that (G1)
fails. Then some path of $\out{\cD}{T}$ from a treatment to a mediator is
open. Its first edge has an arrowhead at the treatment, as all edges of
$\out{\cD}{T}$ at treatments do, so
it is an open back-door path of $\cD$, and
(G1$'$) fails. Suppose that (G2) fails.
Then some path of $\inn{\cD}{T}$ from a treatment to an outcome is open
given $Z$. Its part from its last treatment $T_0$ on is open given $Z$ as
well, and it is a proper front-door path, since no edge of $\inn{\cD}{T}$ has an
arrowhead at $T_0$. As ancestors in $\inn{\cD}{T}$ are ancestors in $\cD$,
this part is open given $Z$ in $\cD$, so (G2$'$) fails.
This concludes the proof of \zcref[S]{prop:wr-paths}.
\end{proof}

The converse fails, that is, the conditions of \zcref[S]{def:wr} do not
imply those of \zcref[S]{def:wr-paths}. Indeed, in the first graph of
\zcref[S]{ex:paths-through}, (G1$'$) fails and (G1) holds. The following
example similarly shows that (G2$'$) can fail even though (G2)
holds.

\begin{example}[A collider that reaches the mediators through a treatment]\label{ex:collider}
Let $\cD$ be $T_1 \to X \to T_2 \to Z \to Y$, $X \leftarrow U \to Y$, with
$T = \{T_1, T_2\}$, an extra node $X$, and a latent node $U$, so that
$\cG$ is $T_1 \to X \to T_2 \to Z \to Y$, $X \leftrightarrow Y$. In $\cD$, the
proper front-door path $T_1 \to X \leftarrow U \to Y$ is open given $Z$, since its
collider $X$ is an ancestor of $Z$ through $T_2$, so (G2$'$) fails. In
$\inn{\cD}{T}$, $X$ is not an ancestor
of $Z$, and (G2) holds. So do (G1) and (P1)--(P3), and, by \zcref[S]{thm:wr},
$\phi_Z$ is identifying.
\end{example}

Read over the paths of the latent projection $\Pi(\cG)$ onto the role nodes,
however, (G2$'$) is equivalent to (G2), by \zcref[S]{lem:paths}(b) and \zcref[S]{lem:proj}.
Indeed, as all nodes of $\Pi(\cG)$ are role nodes, the proper front-door paths
of $\Pi(\cG)$ that are open given $Z$, cut at their first outcome, are
exactly the edges and paths of \zcref[S]{lem:paths}(b).

\subsection{Implications for generality, soundness, and necessity}\label{app:paths-results}

The path and separation forms differ in what they imply about
generality, soundness, and necessity. We start with generality,
first for the separation forms. As stated in \zcref[S]{sec:criteria}, (G2)
implies (P1): if (P1) failed, some directed path from a treatment
to an outcome would avoid the mediators, and its part from its last
treatment on would be a proper front-door path of $\inn{\cG}{T}$ that is open
given $Z$, so (G2) would fail. Moreover, the classical front-door criterion
(\zcref[S]{def:pearl}) implies the generalized one (\zcref[S]{def:wr}). \zcref[S]{prop:fd-gfd}
states this, and we prove it here.

\begin{proof}[of {\zcref[S]{prop:fd-gfd}}]
Recall that $\Pi(\cG)$ is the latent projection onto the role nodes.
Suppose that $Z$ satisfies (P1)--(P3). Condition (G1) is (P2). Suppose
that (G2) fails. By \zcref[S]{lem:proj}, it also fails in $\inn{\Pi(\cG)}{T}$, so,
by \zcref[S]{lem:paths}(b), the graph $\Pi(\cG)$ contains an edge $T_0 \to Y_0$ or
a path $T_0 \to Z_1 \leftrightarrow \cdots \leftrightarrow Z_k \ots Y_0$, with $T_0 \in T$,
$Z_1, \dots, Z_k \in Z$, $Y_0 \in Y$, and $k \geq 1$. An edge $T_0 \to Y_0$
of $\Pi(\cG)$ comes from a directed path of $\cG$ from $T_0$ to $Y_0$
through extra nodes, contradicting (P1). The edge $Z_k \ots Y_0$ has an
arrowhead at $Z_k$, so it is an edge of
$\out{\Pi(\cG)}{Z} = \Pi(\out{\cG}{Z})$ (\zcref[S]{lem:proj}(c)), and it is open given
$T$. By \zcref[S]{lem:proj}(b), $Z_k$ and $Y_0$ are $m$-connected given $T$ in
$\out{\cG}{Z}$, contradicting (P3). This concludes the proof of
\zcref[S]{prop:fd-gfd}.
\end{proof}

Therefore, the generalized criterion
accepts all sets of mediators that the classical front-door criterion
accepts, and, by \zcref[S]{ex:weaker}, it accepts more.
The same does not hold if we read the criteria over the paths of $\cD$.
In \zcref[S]{ex:collider}, by \zcref[S]{prop:pearl-paths}, $Z$ satisfies the classical front-door
criterion over the paths of $\cD$ (\zcref[S]{def:pearl-paths}),
but it does not satisfy the generalized
front-door criterion over the paths of $\cD$ (\zcref[S]{def:wr-paths}).
So the claims of \citet{Wu2026} that
their criterion strictly generalizes that of Pearl
\citep[p.~10]{Wu2026}, and that their second condition is weaker than
Pearl's first and third conditions together \citep[Section~3.1]{Wu2026},
hold for the separation forms, but not over the paths of $\cD$.

Soundness, by contrast, carries over to the path forms.
By \zcref[S]{prop:pearl-paths,prop:fd-gfd}, the classical front-door criterion over
paths (\zcref[S]{def:pearl-paths}) implies the generalized criterion (\zcref[S]{def:wr}),
so \zcref[S]{thm:wr} proves Theorem~2 of \citet{Pearl1995} and
extends it to several treatments and outcomes. By \zcref[S]{prop:wr-paths}, the
generalized criterion over paths (\zcref[S]{def:wr-paths}) implies \zcref[S]{def:wr} as
well, so \zcref[S]{thm:wr} also implies Theorem~3.5 of
\citet{Wu2026}.
Even if (P2$'$) and (P3$'$) are read with all back-door
paths, as in \zcref[S]{ex:paths-through}, the classical
front-door criterion over paths
remains sound, since the conditions only become stricter,
but it then rejects more formulas that are identifying.

The necessity of (G2), however, carries over only to the paths of
$\Pi(\cG)$. Condition (G2) is necessary (\zcref[S]{sec:complete}), and so is
(G2$'$) read over the paths of $\Pi(\cG)$, since it is then equivalent to
(G2). Over the paths of $\cD$, it is not. Indeed, in \zcref[S]{ex:collider}, (G2$'$)
fails, although $\phi_Z$ is identifying.
Theorem~3.6 of \citet{Wu2026}, therefore, holds
over the paths of $\Pi(\cG)$, but not over those of $\cD$.

\appsection{Soundness of the reduced criterion}\label{app:soundness}

We prove \zcref[S]{lem:exact} and \zcref[S]{thm:wr}, which together give the
soundness of the reduced criterion (\zcref[S]{prop:reduced-sound}).

\begin{proof}[of {\zcref[S]{lem:exact}}]
Write $M'=M \setminus \{Z_0\}$, so that
\[
  \phi_M=\sum_{m',z_0}p(m',z_0 \mid t)\sum_{t'}p(y \mid t',m',z_0)p(t').
\]
If rule A applies, the global Markov property gives
$p(y \mid t',m',z_0)=p(y \mid t', m')$, so the
inner sum does not depend on $z_0$, and summing $p(m', z_0 \mid t)$
over $z_0$ leaves $p(m' \mid t)$. This gives
$\phi_{M'}$. If rule B applies, it gives
$p(z_0 \mid m',t)=p(z_0 \mid m')=p(z_0 \mid m',t')$.
Writing $p(m',z_0 \mid t)=p(m' \mid t)p(z_0 \mid m',t')$
inside the sum over $t'$, and exchanging the sums over $z_0$
and $t'$ gives
\[
  \phi_M=\sum_{m'}p(m' \mid t)\sum_{t'}p(t')\sum_{z_0}p(z_0 \mid m',t')p(y \mid t',m',z_0)=\phi_{M'},
\]
since the innermost sum is $p(y \mid t',m')$.
This concludes the proof of \zcref[S]{lem:exact}.
\end{proof}

\begin{proof}[of {\zcref[S]{thm:wr}}]
Fix a causal model of $\cG$, with graph $\cD$ and observational
density $p$. Let $W=T \sqcup Y \sqcup Z$, and let
$\mathcal{P}=\Pi(\cD, W)$, whose nodes are the role nodes.
Following \citet[Section~4]{Wu2026},
we work on $\mathcal{P}$ rather than on $\cD$.
We first show that the rules of the do-calculus
and conditions (G1) and (G2) of \zcref[S]{def:wr}
apply also to $\mathcal{P}$. Then, we assume six separations (S1)--(S6)
in $\mathcal{P}$ and use the rules to rewrite $p(y \mid \doop(t))$
as the front-door formula $\phi_Z$.
Finally, we derive (S1)--(S6) from (G1) and (G2).

For all pairwise disjoint $A,B,C,S \subseteq W$, the rules
of the do-calculus
\citep[][Theorem~5.1.2]{Pearl1995,Forre2025}
applied to $\mathcal{P}$ instead of $\cD$, would read as
follows: for almost all values,
\begin{enumerate}[label=(R\arabic*)]
  \item $p(a \mid \doop(b),c,s)=p(a \mid \doop(b),s)$ if
    $A \perp C \mid B \sqcup S$ in $\inn{\mathcal{P}}{B}$;
  \item $p(a \mid \doop(b,c), s)=p(a \mid \doop(b),c,s)$ if
    $A \perp C \mid B \sqcup S$ in $\inout{\mathcal{P}}{B}{C}$;
  \item $p(a \mid \doop(b,c), s)=p(a \mid \doop(b),s)$ if no node of
    $C$ is an ancestor of a node of $S$ in $\inn{\mathcal{P}}{B}$, and
    $A \perp C \mid B \sqcup S$ in $\inn{\mathcal{P}}{B \sqcup C}$.
\end{enumerate}

Rule (R3) is the special case of the third rule of the do-calculus
in which no node of $C$ is an ancestor of a node of $S$,
which is all the proof needs.

\citet{Wu2026} state the rules with $\cD$ in
place of $\mathcal{P}$. The rules can be read on this projection
for two reasons. First, by \zcref[S]{lem:proj}(c), removing edges at nodes
of $W$ commutes with projecting $\cD$ onto $W$, so for instance we
have $\inout{\mathcal{P}}{B}{C}=\Pi(\inout{\cD}{B}{C}, W)$. Second, by
\zcref[S]{lem:proj}(b) and (d), projection preserves $m$-separations
and ancestral relations among the nodes of $W$. Therefore,
the conditions of the rules hold in $\cD$ if and only if they
hold in $\mathcal{P}$. For the same reasons, conditions (G1) and (G2)
of \zcref[S]{def:wr} hold in $\mathcal{P}$ as well. Since $\cG=\Pi(\cD, O)$
and $\out{\cG}{T}=\Pi(\out{\cD}{T},O)$, condition (G1) is equivalent
to $T \perp Z$ in $\out{\cD}{T}$, and hence in
$\Pi(\out{\cD}{T},W)=\out{\mathcal{P}}{T}$. Similarly, (G2) holds in
$\inn{\mathcal{P}}{T}$.

From conditions (G1) and (G2) of \zcref[S]{def:wr}, we can derive the
following facts.
\begin{enumerate}[label=(F\arabic*)]
  \item $\mathcal{P}$ has no edge from a treatment to an outcome.
    Such an edge has no arrowheads at a treatment, so it lies
    in $\inn{\mathcal{P}}{T}$, and would form a path from $T$ to
    $Y$ without interior nodes, so open given $Z$, contradicting (G2).
  \item No mediator is an ancestor of a treatment in $\mathcal{P}$, and no
    bidirected edge of $\mathcal{P}$ joins a mediator and a treatment.
    Indeed, a directed path from a mediator to a treatment,
    cut at its first treatment and read backwards, and the
    bidirected edge would be open proper back-door paths
    from a treatment to a mediator, contradicting (G1)
    by \zcref[S]{lem:paths}(a).
\end{enumerate}

To rewrite the interventional distribution as the front-door
formula, let $Z_{\ch}$ be the set of mediators that
are children of treatments in $\mathcal{P}$, and $Z_{\nch}=Z \setminus Z_{\ch}$.
We assume the following conditions for now,
and prove them below.
\begin{enumerate}[label=(S\arabic*)]
  \item $Z \perp T$ in $\out{\mathcal{P}}{T}$;
  \item $Y \perp Z_{\ch} \mid T \sqcup Z_{\nch}$ in $\inout{\mathcal{P}}{T}{Z_{\ch}}$;
  \item no treatment is an ancestor of a node of $Z_{\nch}$ in $\inn{\mathcal{P}}{Z_{\ch}}$,
    and $Y \perp T \mid Z$ in $\inn{\mathcal{P}}{T \sqcup Z_{\ch}}$;
  \item $T \perp Z_{\nch} \mid Z_{\ch}$ in $\inn{\mathcal{P}}{Z_{\ch}}$;
  \item $T \perp Z_{\ch}$ in $\inn{\mathcal{P}}{Z_{\ch}}$; and
  \item $Y \perp Z_{\ch} \mid T \sqcup Z_{\nch}$ in $\out{\mathcal{P}}{Z_{\ch}}$.
\end{enumerate}
Given these, the rules of the do-calculus give, for almost all
$t, t', z=(z_{\ch}, z_{\nch})$, and $y$,
\begin{alignat*}{2}
  p(z \mid \doop(t)) &= p(z \mid t)
    && \qquad \text{by (R2) and (S1)}, \\
  p(y \mid \doop(t), z) &= p(y \mid \doop(t, z_{\text{ch}}), z_{\text{nch}})
    && \qquad \text{by (R2) and (S2)}, \\
  &= p(y \mid \doop(z_{\text{ch}}), z_{\text{nch}})
    && \qquad \text{by (R3) and (S3)}, \\
  p(t' \mid \doop(z_{\text{ch}}), z_{\text{nch}}) &= p(t' \mid \doop(z_{\text{ch}}))
    && \qquad \text{by (R1) and (S4)}, \\
  &= p(t')
    && \qquad \text{by (R3) and (S5)}, \\
  p(y \mid \doop(z_{\text{ch}}), t', z_{\text{nch}}) &= p(y \mid t', z)
    && \qquad \text{by (R2) and (S6)}.
\end{alignat*}
By the law of total probability under $\doop(t)$, and using the first
three identities,
\[
  p(y \mid \doop(t)) = \sum_z p(z \mid \doop(t)) p(y \mid \doop(t), z)=
  \sum_z p(z \mid t) p(y \mid \doop(z_{\ch}), z_{\nch}).
\]
By the law of total probability under $\doop(z_{\ch})$ and the last three
identities,
\[
  p(y \mid \doop(z_{\ch}), z_{\nch})=\sum_{t'} p(t' \mid \doop(z_{\ch}), z_{\nch})
  p(y \mid \doop(z_{\ch}), t', z_{\nch})=\sum_{t'}p(t')p(y \mid t',z).
\]
Combining the two gives $p(y \mid \doop(t))=\phi_Z$.
It remains to show (S1)--(S6).

\paragraph{Condition (S1).} This is condition (G1) in $\mathcal{P}$, which we proved above.

\paragraph{Conditions (S2) and (S6).} Take a path from $Z_{\ch}$ to $Y$ that is open given
$T \sqcup Z_{\nch}$ in $\inout{\mathcal{P}}{T}{Z_{\ch}}$ for (S2) and in
$\out{\mathcal{P}}{Z_{\ch}}$ for (S6). Let $Z_0$ be its last node in $Z_{\ch}$,
$Y_0$ its first outcome after $Z_0$, and $\pi$ its part from $Z_0$
to $Y_0$. The path $\pi$ is open given $T \sqcup Z_{\nch}$, as part of an
open path, and its interior nodes lie in the conditioning
set $T \sqcup Z_{\nch}$. So they are colliders, and the edges between
them are bidirected. Moreover, the first edge of $\pi$ has an arrowhead
at $Z_0$, since the edges out of $Z_{\ch}$ are removed. Finally, $\pi$
contains no treatment. Indeed, in (S2), no edge has an arrowhead
at a treatment, so a treatment cannot be a collider; in (S6), the
first treatment on $\pi$ would be a collider, joined by a bidirected
edge to the node before it, which is $Z_0$ or a node of $Z_{\nch}$,
contradicting (F2). Therefore, the interior nodes of $\pi$ lie
in $Z_{\nch}$, and $\pi$ is
$Z_0 \ots Y_0$ or $Z_0 \leftrightarrow Z_1 \leftrightarrow \cdots \leftrightarrow Z_k \ots Y_0$, with
$Z_1, \dots, Z_k \in Z_{\nch}$ and $k \geq 1$. Since $Z_0 \in Z_{\ch}$ is a
child of a treatment, $\mathcal{P}$ has an edge $T_0 \to Z_0$ for some
$T_0 \in T$, and $T_0$ does not lie on $\pi$. So $\mathcal{P}$ contains the
path $T_0 \to Z_0 \ots Y_0$ or
$T_0 \to Z_0 \leftrightarrow Z_1 \leftrightarrow \cdots \leftrightarrow Z_k \ots Y_0$. By \zcref[S]{lem:paths}(b),
the separation $T \perp Y \mid Z$ fails in $\inn{\mathcal{P}}{T}$,
contradicting (G2).

\paragraph{Condition (S3).} Take a directed path of $\inn{\mathcal{P}}{Z_{\ch}}$ from a treatment to
$Z_{\nch}$, and let $T_0$ be its last treatment. The path continues with
an edge $T_0 \to X$. By the choice of $T_0$, $X$ is not a treatment,
and by (F1) it is not an outcome. Therefore, $X$ is a mediator, and,
as a child of a treatment, it lies in $Z_{\ch}$. But $\inn{\mathcal{P}}{Z_{\ch}}$
has no edge into $Z_{\ch}$, so no such path exists.
The separation follows from condition (G2),
since $\inn{\mathcal{P}}{T \sqcup Z_{\ch}}$ is obtained from $\inn{\mathcal{P}}{T}$
by deleting edges, which preserves the separation (G2) (\zcref[S]{app:graphs}).

\paragraph{Condition (S4).} In $\inn{\mathcal{P}}{Z_{\ch}}$, no edge has an arrowhead at a node of $Z_{\ch}$,
so the nodes of $Z_{\ch}$ are never colliders, and their only ancestors
are themselves. A path that is open given $Z_{\ch}$ therefore has no
collider and avoids $Z_{\ch}$, so it is open. Take such a path from a treatment to
$Z_{\nch}$, and cut it at its last treatment $T_0$. If its first edge has
an arrowhead at $T_0$, it is an open proper back-door path from $T_0$ to a
mediator, against condition (G1) by \zcref[S]{lem:paths}(a). Otherwise, it starts
with an edge $T_0 \to X$, where $X$ is a role node. In particular, $X$ is not
a treatment, by the choice of $T_0$, not an outcome, by (F1), not
in $Z_{\ch}$, which the path avoids, and not in $Z_{\nch}$, since a child
of a treatment lies in $Z_{\ch}$. So no such path exists, and (S4) holds.

\paragraph{Condition (S5).} An open path of $\inn{\mathcal{P}}{Z_{\ch}}$ from $Z_{\ch}$ to $T$ has no collider,
and its edge at its endpoint of $Z_{\ch}$ has a tail there. So, read from
this endpoint, it is a directed path from a mediator to a treatment,
against (F2).

This proves that (G1) and (G2) imply (S1)--(S6) and
completes the proof of \zcref[S]{thm:wr}.
\end{proof}

Combining the two results gives \zcref[S]{prop:reduced-sound}.

\begin{proof}[of {\zcref[S]{prop:reduced-sound}}]
Let a reduction
$Z = Z^{(0)} \supsetneq Z^{(1)} \supsetneq \cdots \supsetneq Z^{(m)}$
satisfy the reduced criterion, and fix a causal model of $\cG$,
with observational density $p$.
\zcref[S]{lem:exact}, applied along the reduction, gives, for almost all $t$,
$\llbracket \phi_Z \rrbracket(p; t)=\llbracket \phi_{Z^{(m)}} \rrbracket(p; t)$ almost everywhere,
and \zcref[S]{thm:wr}, applied with mediators $Z^{(m)}$, gives, for almost
all $t$, $\llbracket \phi_{Z^{(m)}} \rrbracket(p; t)=p(\cdot \mid \doop(t))$
almost everywhere. This concludes the proof of \zcref[S]{prop:reduced-sound}.
\end{proof}

\appsection{Linear Gaussian models}\label{app:gaussian}

\zcref[S]{app:necessity} shows that, if a condition of the non-iterative
criterion (\zcref[S]{def:noniter}) fails, then, for all directed acyclic graphs
$\cD$ over $O \sqcup L$ with $\Pi(\cD,O)=\cG$, $\phi_Z$ is not
identifying relative to the linear Gaussian models with graph $\cD$.
Here, we give the results on linear Gaussian models that we will use
to prove that result.
The front-door formula \eqref{eq:fd} combines two conditional densities:
that of $Z$ given $T$, and that of $Y$ given $T$ and $Z$.
In linear Gaussian models, both are normal, and
their means are the regressions of $Z$ on $T$ and
of $Y$ on $T$ and $Z$, so the formula computes
the effect of $T$ on $Y$ through $Z$ as a product of regression
coefficients. The first result (\zcref[S]{lem:gauss}) shows that $\phi_Z$
agrees with the interventional distribution if and only if this
product equals the total effect of $T$ on $Y$, so, to show
that $\phi_Z$ fails, it suffices to find a model in which
they differ. The second (\zcref[S]{lem:reg}) relates the regression
coefficients to $m$-separation in $\cG$, which we use to find
such models.

Throughout, $\cD$ is a directed acyclic graph over $O \sqcup L$
with $\Pi(\cD, O)=\cG$. We first parametrize the
linear Gaussian models with graph $\cD$
(\zcref[S]{sec:setting}). A parameter $\theta$ consists of, for all
nodes $X$ of $\cD$, an intercept $\alpha_X \in \mathbb{R}$ and a variance
$\omega_X > 0$, and, for all edges $U \to X$ of $\cD$, a coefficient
$\lambda_{U X} \in \mathbb{R}$, which may be zero, so that the set of parameters is
$\Theta_{\cD} = \mathbb{R}^n \times (0, \infty)^n \times \mathbb{R}^m$, where $n$ and $m$
are the numbers of nodes and of edges of $\cD$. For all
$\theta \in \Theta_{\cD}$, the linear Gaussian model with parameter $\theta$
has, for all nodes $X$ of $\cD$ and values $u$ of $\pa(X)$,
the conditional distribution
\[
  X \mid \pa(X) = u \: \sim \: \mathcal{N}\Bigl(\alpha_X + \sum_{U \in \pa(X)} \lambda_{U X} \, u_U, \: \omega_X\Bigr),
\]
where $\pa(X)$ is the set of parents of $X$ in $\cD$ and $u_U$
is the value of $U$ in $u$. We write $p_\theta$ for its
observational density and $p_\theta(y \mid \doop(t))$ for its
interventional densities. The density $p_\theta$
is normal with a positive definite covariance matrix, hence positive,
as \zcref[S]{sec:setting} requires,
so linear Gaussian models are causal models of $\cG$.
The linear Gaussian models with graph $\cD$ are the models with parameters
in $\Theta_{\cD}$, so, for all $M \subseteq Z$, the front-door formula
$\phi_M$ is identifying relative to them if and only if,
for all $\theta \in \Theta_{\cD}$ and almost all $t \in \mathbb{R}^T$,
$\llbracket \phi_M \rrbracket(p_\theta; t) = p_\theta(\cdot \mid \doop(t))$
almost everywhere.

Let $\theta \in \Theta_{\cD}$. We write $\Sigma$ for the
covariance matrix of $p_\theta$, with rows and columns
indexed by nodes, and, for instance, $\Sigma_{Z T}$
for its block with the rows of $Z$ and the columns
of $T$. We also write $\mu_T = E_\theta(T)$,
$\mu_Z = E_\theta(Z)$, and $\mu_Y = E_\theta(Y)$
for the marginal means of $T$, $Z$, and $Y$. As $p_\theta$
is normal with a positive definite covariance matrix,
the conditional means of $Z$ given $T$ and of $Y$
given $T$ and $Z$ are affine functions of the
conditioning variables,
\begin{equation}\label{eq:regressions}
  E_\theta(Z \mid T) = \mu_Z + C_\theta (T - \mu_T), \quad
  E_\theta(Y \mid T, Z) = \mu_Y + A_\theta (T - \mu_T) + B_\theta (Z - \mu_Z),
\end{equation}
with $C_\theta = \Sigma_{Z T} \Sigma_{T T}^{-1}$, and
with $A_\theta$ and $B_\theta$ the blocks for $T$ and $Z$
of $\Sigma_{Y (T \sqcup Z)} \Sigma_{(T \sqcup Z) (T \sqcup Z)}^{-1}$.
These conditional means are the regressions of $Z$ on
$T$ and of $Y$ on $T$ and $Z$,
and $A_\theta$, $B_\theta$, and $C_\theta$ are their
matrices of regression coefficients, also
indexed by nodes: for instance, for all
$Z_0 \in Z$ and $T_0 \in T$, $(C_\theta)_{Z_0 T_0}$
is the coefficient of $T_0$ in the regression of
$Z_0$ on $T$.
The residuals $\zeta_\theta = Z - E_\theta(Z \mid T)$ and
$\eta_\theta = Y - E_\theta(Y \mid T, Z)$ are normal with mean zero
and independent of $T$ and of $(T, Z)$, respectively. So, for all
$t \in \mathbb{R}^T$ and $z \in \mathbb{R}^Z$,
\begin{equation}\label{eq:conditionals}
  \begin{gathered}
    Z \mid T = t \: \sim \: \mathcal{N}(\mu_Z + C_\theta (t - \mu_T), \: \var(\zeta_\theta)), \\
    Y \mid T = t, Z = z \: \sim \: \mathcal{N}(\mu_Y + A_\theta (t - \mu_T) + B_\theta (z - \mu_Z), \: \var(\eta_\theta)).
  \end{gathered}
\end{equation}
For all $Y_0 \in Y$ and
$T_0 \in T$, the total effect $(\tau_\theta)_{Y_0 T_0}$ of $T_0$ on
$Y_0$ is the sum, over the directed paths of $\cD$ from $T_0$ to
$Y_0$ that contain no other treatment, of the products of the
coefficients of their edges.

\begin{lemma}[Agreement in linear Gaussian models]\label{lem:gauss}
  For all $\theta \in \Theta_{\cD}$, the identity $B_\theta C_\theta = \tau_\theta$
  holds if and only if, for almost all $t \in \mathbb{R}^T$,
  $\llbracket \phi_Z \rrbracket(p_\theta; t) = p_\theta(\cdot \mid \doop(t))$ almost
  everywhere. Hence $\phi_Z$ is identifying
  for $Y \mid \doop(T)$ relative to the linear
  Gaussian models with graph $\cD$ if and only if,
  for all $\theta \in \Theta_{\cD}$,
  $B_\theta C_\theta = \tau_\theta$.
\end{lemma}

\begin{proof}
We drop the index $\theta$, and fix $t \in \mathbb{R}^T$. We compute the
interventional density and the formula at $t$, and then compare them.

We start with the interventional density. Given an order of the nodes
of $\cD$ in which parents precede their children, for all nodes $X$,
the residual
$\varepsilon_X = X - \alpha_X - \sum_{U \in \pa(X)} \lambda_{U X} U$
is distributed as $\mathcal{N}(0, \omega_X)$ given the nodes before $X$,
so it is independent of these nodes, and hence of their residuals.
By induction along the order, the residuals are independent.
For all $Y_0 \in Y$, write
$Y_0 = \alpha_{Y_0} + \sum_{U \in \pa(Y_0)} \lambda_{U Y_0} U + \varepsilon_{Y_0}$,
and, recursively, substitute the same expression for all parents that
are not treatments. As $\cD$ is acyclic, this ends and gives
\begin{equation}\label{eq:target}
  Y = \tau T + \xi, \quad \quad
  \xi_{Y_0} = \sum_{X \notin T} \gamma_{X Y_0} \, (\alpha_X + \varepsilon_X),
\end{equation}
where, for all nodes $X \notin T$ of $\cD$
other than $Y_0$, $\gamma_{X Y_0}$ is the
sum, over the directed paths from $X$ to $Y_0$ that contain no
treatment, of the products of their coefficients, and
$\gamma_{Y_0 Y_0} = 1$. Under $\doop(T = t)$, the truncated
factorization keeps the conditional distributions of the nodes other
than the treatments, so their residuals have the same joint
distribution, and the same substitution gives $Y = \tau t + \xi'$, with
$\xi'$ distributed as $\xi$. Taking means in \eqref{eq:target} gives
$E(\xi) = \mu_Y - \tau \mu_T$, so $p(\cdot \mid \doop(t))$ is the
normal density with mean $\mu_Y + \tau (t - \mu_T)$ and covariance
matrix $\var(\xi)$.

Next, we consider the formula. As $\zeta$ is independent of $T$, and
$\eta$ of $(T, Z)$, and hence of $(T, \zeta)$, the variables $T$,
$\zeta$, and $\eta$ are independent.
By~\eqref{eq:conditionals}, $p(z \mid t)$ is the density of
$\mu_Z+C(t-\mu_T)+\zeta$, and $p(y \mid t',z)$ that of
$\mu_Y+A(t'-\mu_T)+B(z-\mu_Z)+\eta$. The formula~\eqref{eq:fd}
averages $p(y \mid t',z)$ over $z$ drawn from $p(z \mid t)$
and, independently, $t'$ drawn from $p(t')$. So
$\llbracket \phi_Z \rrbracket(p; t)$ is the density of
$\mu_Y + A (T - \mu_T) + B \{C (t - \mu_T) + \zeta\} + \eta$.
This is the normal density whose mean and covariance matrix are,
respectively,
\begin{equation}\label{eq:fdgauss}
  \mu_Y + B C (t - \mu_T), \quad \quad
  A \Sigma_{T T} A^\top + B \var(\zeta) B^\top + \var(\eta).
\end{equation}

The two densities are normal, with means $\mu_Y + \tau (t - \mu_T)$ and
$\mu_Y + B C (t - \mu_T)$, and with covariance matrices that do not
depend on $t$. If they agree for almost all $t$, then so do their
means, which are affine in $t$, so $B C = \tau$. Conversely, suppose
that $B C = \tau$. Then the means agree for all $t$. Substituting
$Z - \mu_Z = C (T - \mu_T) + \zeta$ into
$Y = \mu_Y + A (T - \mu_T) + B (Z - \mu_Z) + \eta$ gives
\[
  Y - \mu_Y - \tau (T - \mu_T) = A (T - \mu_T) + B \zeta + \eta.
\]
By \eqref{eq:target}, the left-hand side is $\xi - E(\xi)$, and, as $T$,
$\zeta$, and $\eta$ are independent, $\var(\xi)$ is the covariance matrix
in \eqref{eq:fdgauss}. So, for all $t$, the two densities agree.
This completes the proof of \zcref[S]{lem:gauss}.
\end{proof}

The following result relates the entries of $A_\theta$, $B_\theta$,
and $C_\theta$ to the graph through partial covariances.
For all $\theta \in \Theta_{\cD}$, nodes $U$ and $U'$ of $\cG$,
and $S \subseteq O \setminus \{U,U'\}$,
the partial covariance of $U$ and $U'$ given $S$ under $p_\theta$ is
$\cov_\theta(U, U' \mid S) = \Sigma_{U U'} - \Sigma_{U S} \Sigma_{S S}^{-1} \Sigma_{S U'}$.

\begin{lemma}[Regression coefficients and $m$-separation]\label{lem:reg}
Regression coefficients vanish exactly when certain partial covariances
vanish, and, up to a null set of parameters, partial covariances
vanish exactly when the corresponding $m$-separations hold.
In particular:
\begin{enumerate}[label=(\alph*)]
  \item for all $\theta \in \Theta_{\cD}$, $Y_0 \in Y$, $T_0 \in T$, and
    $Z_0 \in Z$, the entries $(A_\theta)_{Y_0 T_0}$,
    $(B_\theta)_{Y_0 Z_0}$, and $(C_\theta)_{Z_0 T_0}$
    vanish if and only if
    $\cov_\theta(Y_0, T_0 \mid (T \setminus \{T_0\}) \sqcup Z)$,
    $\cov_\theta(Y_0, Z_0 \mid T \sqcup (Z \setminus \{Z_0\}))$, and
    $\cov_\theta(Z_0, T_0 \mid T \setminus \{T_0\})$, respectively, vanish;
  \item for all distinct nodes $U$ and $U'$ of $\cG$ and
    $S \subseteq O \setminus \{U, U'\}$, if $U \perp U' \mid S$ in $\cG$,
    then, for all $\theta \in \Theta_{\cD}$, $\cov_\theta(U, U' \mid S) = 0$;
    otherwise, for almost all $\theta \in \Theta_{\cD}$,
    $\cov_\theta(U, U' \mid S) \neq 0$.
\end{enumerate}
\end{lemma}

\begin{proof}
We first show (a). By the Frisch-Waugh-Lovell theorem, the coefficient
of a regressor is the partial covariance of the response and this
regressor given the other regressors, divided by the partial variance
of this regressor, which is positive.

We now turn to (b).
By \citet[Proposition~1]{Richardson2023},
$m$-separation in $\cG=\Pi(\cD,O)$ is $d$-separation in $\cD$, and,
by definition, $p_\theta$ is the marginal over $O$ of the linear
Gaussian model with graph $\cD$ and parameter $\theta$. So both statements
concern the linear Gaussian model with graph $\cD$.
The first is the global Markov property \citep{Lauritzen1996}, since
for Gaussians conditional independence of two variables is
vanishing partial covariance. The second is generic faithfulness,
that is, for almost all parameters, the linear Gaussian model
of a directed acyclic graph is faithful to it
(\citealp{Spirtes2000}, Theorem~3.2; \citealp{Meek1995};
\citealp{Boeken2026}).
This concludes the proof of \zcref[S]{lem:reg}.
\end{proof}

\appsection{Necessity of the non-iterative criterion}\label{app:necessity}

\begin{figure}[t]
  \centering
  \setlength{\tabcolsep}{3.5mm}
  \begin{tabular}{@{}cccc@{}}
    \begin{tikzpicture}[graph, baseline=(current bounding box.center)]
      \node (T) at (0, 0) {$T$};
      \node (Z) at (1, 0) {$Z$};
      \node (Y) at (2, 0) {$Y$};
      \draw[<->] (T) -- (Z);
      \draw[->] (Z) -- (Y);
    \end{tikzpicture}
    &
    \begin{tikzpicture}[graph, baseline=(current bounding box.center)]
      \node (T) at (0, 0) {$T$};
      \node (Z) at (1, 0) {$Z$};
      \node (Y) at (2, 0) {$Y$};
      \draw[<->] (T) -- (Z);
      \draw[<->] (Z) -- (Y);
    \end{tikzpicture}
    &
    \begin{tikzpicture}[graph, baseline=(current bounding box.center)]
      \node (T) at (0, 0) {$T$};
      \node (Y) at (1, 0) {$Y$};
      \node (Z) at (2, 0) {$Z$};
      \draw[<->] (T) -- (Y);
      \draw[->] (Y) -- (Z);
    \end{tikzpicture}
    &
    \begin{tikzpicture}[graph, baseline=(current bounding box.center)]
      \node (Z) at (0, 0) {$Z$};
      \node (T1) at (1, 0) {$T_1$};
      \node (T2) at (2, 0) {$T_2$};
      \node (Y) at (3, 0) {$Y$};
      \draw[->] (Z) -- (T1);
      \draw[<->] (T1) -- (T2);
      \draw[<->] (T2) -- (Y);
    \end{tikzpicture}
    \\[3mm]
    (a) & (b) & (c) & (d)
  \end{tabular}
  \caption{Four acyclic directed mixed graphs, with treatments $T$,
  $T_1$, and $T_2$, mediator $Z$, and outcome $Y$. In (a) and (b),
  the mediator is joined to the treatment by a bidirected edge, and
  to the outcome by a directed edge in (a) and by a bidirected edge
  in (b). In (c), the treatment is joined to the outcome by a
  bidirected edge, and the outcome is a parent of the mediator.
  In (d), the mediator is a parent of $T_1$, and $T_2$ is joined
  to $T_1$ and to the outcome by bidirected edges.}
  \label{fig:failures}
  \alttext{Four panels, each with its nodes in a row. Panel (a): from
  left to right T, Z, and Y; a bidirected edge connects T and Z, and a
  directed edge points from Z to Y. Panel (b): T, Z, and Y; bidirected
  edges connect T and Z, and Z and Y. Panel (c): T, Y, and Z; a
  bidirected edge connects T and Y, and a directed edge points from Y
  to Z. Panel (d): Z, T1, T2, and Y; a directed edge points from Z to
  T1, and bidirected edges connect T1 and T2, and T2 and Y. No other
  edges are present.}
\end{figure}
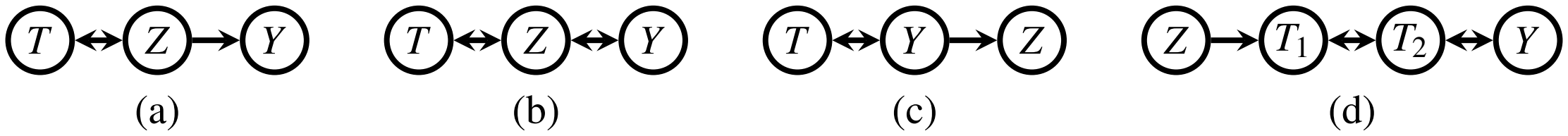

We show that, for all directed acyclic graphs $\cD$ over
$O \sqcup L$ with $\Pi(\cD,O)=\cG$, if $\phi_Z$ is identifying
relative to the linear Gaussian models with graph $\cD$, then $Z$
satisfies the non-iterative criterion (\zcref[S]{prop:necessity}).
We first illustrate its four conditions with the graphs
of \zcref{fig:failures}, which are paths of the shapes
that the proof constructs when a condition fails.
Recall that $\cH$ is $\Pi(\cG)$ without the $T$-headed
outcome edges, and that $T_{\ots Y}$ is the set of
treatments that are endpoints of $T$-headed outcome
edges.

\begin{example}[Reading the four conditions]\label{ex:failures}
The graphs of \zcref{fig:failures} violate only (N1), (N2), (N3),
and (N4), respectively. They have no extra nodes,
so $\Pi(\cG) = \cG$, and no treatment has a child, so removing the
directed edges out of $T$ changes neither $\cH$ nor $\Pi(\cG)$.
In (a) and (b), no edge joins the treatment and the outcome,
so there is no $T$-headed outcome edge, $\cH = \cG$, and (N3) and
(N4) hold. In (a), the only path between $T$ and $Y$,
$T \leftrightarrow Z \to Y$,
is open but blocked given $Z$, so only (N1) fails. In (b),
the only such path, $T \leftrightarrow Z \leftrightarrow Y$, is blocked
by the collider $Z$ but open given $Z$, so only (N2) fails.
In (c) and (d), removing the $T$-headed outcome edges
$T \leftrightarrow Y$ and $T_2 \leftrightarrow Y$ leaves no path between a
treatment and the outcome, so (N1) and (N2) hold.
In (c), the path $T \leftrightarrow Y \to Z$ is open, so (N3) fails,
whereas (N4) holds, as no edge joins $Z$ and $T$.
In (d), $Z \to T_1 \leftrightarrow T_2 \leftrightarrow Y$ is a path of (N4), with $k = 2$,
and the only path between $T_2 \in T_{\ots Y}$ and
$Z$, $T_2 \leftrightarrow T_1 \leftarrow Z$, is blocked by the collider $T_1$,
so only (N4) fails. So, by \zcref[S]{prop:necessity},
$\phi_Z$ is not identifying in these graphs.
\end{example}

Fix a directed acyclic graph $\cD$ over $O \sqcup L$
with $\Pi(\cD,O)=\cG$, and call the nodes of $\cD$ that are not
role nodes, observed or latent, its extra nodes.
By \zcref[S]{lem:proj}(a), $\Pi(\cD, T \sqcup Y \sqcup Z)=\Pi(\cG)$,
so the paths of $\cD$ yield the edges of $\Pi(\cG)$.
For all directed acyclic graphs $\cS$ over $O \sqcup L$, the
linear Gaussian models with graph $\cS$ and their parameters
$\theta \in \Theta_{\cS}$ are defined as for $\cD$ (\zcref[S]{sec:setting}
and \zcref[S]{app:gaussian}), and the results of \zcref[S]{app:gaussian} hold with $\cS$
in place of $\cD$ and $\Pi(\cS, O)$ in place of $\cG$. By \zcref[S]{lem:proj}(b),
$m$-separations among the nodes of $O$ hold in $\cS$ if and
only if they hold in $\Pi(\cS, O)$.

The proof is by contraposition, that is, we show that if a
condition of the criterion fails, then $\phi_Z$ is not
identifying relative to the linear Gaussian models with graph $\cD$.
More precisely, if a condition fails, then $\Pi(\cG)$
contains a path $\rho$ such that $\phi_Z$
is not identifying relative to the linear Gaussian models
with a graph $\cS$ obtained from $\cD$ by keeping
only the edges that yield $\rho$. Then $\phi_Z$ is not
identifying relative to the linear Gaussian models with graph
$\cD$ either, because, for all linear Gaussian models
with graph $\cS$, setting to zero the coefficients
of the deleted edges turns the model
into one with graph $\cD$ with the same observational and interventional
densities over $O$.
The following definition says which edges we keep.

\begin{definition}[Realization of a path]\label{def:realization}
Let $\rho$ be a path of $\Pi(\cG)$, and, for all edges $e$ of $\rho$,
let $\pi_e$ be a path of $\cD$ whose interior nodes are extra nodes
and that yields $e$ in $\Pi(\cD, T \sqcup Y \sqcup Z)=\Pi(\cG)$.
The graph over $O \sqcup L$ whose edges
are the edges of all paths $\pi_e$ is a \emph{realization} of $\rho$.
\end{definition}

A realization of $\rho$ has all the nodes of $\cD$, and hence
the same treatments, outcomes, and mediators, but only edges
that yield $\rho$, as required above. For instance, if $\cD$ is
$T \to Z_2 \to Y$, $T \leftarrow X \to Z_1 \leftarrow U \to Y$, where $X$ is observed
and $U$ is latent, the only realization of the path
$T \leftrightarrow Z_1 \leftrightarrow Y$ of $\Pi(\cG)$ has edges $T \leftarrow X \to Z_1 \leftarrow U \to Y$.
So $Z_2$, which is not on the path, has no edges, and $T$, which
has an arrowhead on the path, has no child. The next lemma shows
that this holds for all realizations, and that they keep the
$m$-connections along the path.

\begin{lemma}[Edges and $m$-connections of realizations]\label{lem:realization}
Let $\cS$ be a realization of a path $\rho$ of $\Pi(\cG)$. Then,
\begin{enumerate}[label=(\alph*)]
  \item for all sub-paths $\sigma$ of $\rho$ and all sets $C$ of role
    nodes such that the colliders of $\sigma$ lie in $C$ and its other
    nodes do not, the endpoints of $\sigma$ are $m$-connected
    given $C$ in $\cS$;
  \item the role nodes that are not on $\rho$ have no edges in $\cS$; and
  \item for all nodes $X$ of $\rho$, if all edges of $\rho$ at $X$ have an
    arrowhead at $X$, then so do all edges of $\cS$ at $X$, and $X$ has
    no child in $\cS$; if all edges of $\rho$ at $X$ have a tail at $X$,
    then so do all edges of $\cS$ at $X$, and $X$ has no parent in $\cS$.
\end{enumerate}
\end{lemma}

\begin{proof}
For all edges $e$ of $\rho$, let $\pi_e$ be the path of $\cD$ chosen
to obtain $\cS$ (\zcref[S]{def:realization}). Its interior nodes are extra
nodes, and the edges of $\cS$ are exactly the edges of the paths
$\pi_e$. As for $\cG$, write $\Pi(\cS) \coloneqq \Pi(\cS, T \sqcup Y \sqcup Z)$.

We first prove (a). Each $\pi_e$ lies in $\cS$ and yields $e$ in
$\Pi(\cS)$ as well, so $\rho$ is a path of both $\Pi(\cG)$ and $\Pi(\cS)$.
Let $\sigma$ and $C$ be as in (a). Then
$\sigma$ is open given $C$ in $\Pi(\cS)$,
as its colliders lie in $C$ and its other nodes do not.
So its endpoints are $m$-connected given $C$ in $\Pi(\cS)$,
and, as they and $C$ are role nodes, also in $\cS$
by \zcref[S]{lem:proj}.

We now turn to (b). Let $f$ be an edge of $\cS$ at a role node $X$,
and let $e$ be an edge of $\rho$ such that $\pi_e$ contains $f$. As
the interior nodes of $\pi_e$ are extra nodes, $X$ is an endpoint
of $\pi_e$, and hence of $e$, and $f$ is the end edge of $\pi_e$ at
$X$. In particular, $X$ lies on $\rho$, so the role nodes that are
not on $\rho$ have no edges in $\cS$.

Finally, we prove (c). Let $X$ be a node of $\rho$. By the proof
of (b), for all edges $f$ of $\cS$ at $X$, there is an edge $e$
of $\rho$ at $X$ such that $f$ is the end edge of $\pi_e$ at $X$.
By the definition of latent projection, if $e$ is $A \to B$, then
$\pi_e$ is a
directed path from $A$ to $B$, with a tail at $A$ and an arrowhead
at $B$, and if $e$ is $A \leftrightarrow B$, then $\pi_e$ has arrowheads at both
ends. So $f$ has an arrowhead at $X$ if $e$ has one, and a tail at
$X$ if $e$ has one. Hence, if all edges of $\rho$ at $X$ have an
arrowhead at $X$, then so do all edges of $\cS$ at $X$, so none of
them is out of $X$, and $X$ has no child in $\cS$. Likewise, if all
edges of $\rho$ at $X$ have a tail at $X$, then so do all edges of
$\cS$ at $X$. This concludes the proof of \zcref[S]{lem:realization}.
\end{proof}

In the proof of \zcref[S]{prop:necessity},
when certain conditions of \zcref[S]{def:noniter} fail,
we construct a path $\rho$
that contains a single treatment $T_0$, and such that all edges
at $T_0$ have an arrowhead at $T_0$. The next result shows
that, in this case, it suffices to check certain $m$-connections
in a realization $\cS$ of $\rho$ to show that $\phi_Z$ is
not identifying relative to the linear Gaussian models with
graph $\cS$.

\begin{lemma}[Sink treatment]\label{lem:sink}
Let $\cS$ be a directed acyclic graph over $O \sqcup L$,
with $T$, $Y$, and $Z$ as in \zcref[S]{sec:setting}, in which
a treatment $T_0$ has no child and the other treatments have no edges.
Suppose that, in $\cS$,
\begin{enumerate}[label=(\alph*)]
  \item $T_0$ is $m$-connected to some mediator, and
  \item $T_0$ is $m$-connected to some outcome given $\emptyset$ or given $Z$.
\end{enumerate}
Then $\phi_Z$ is not identifying relative to the linear Gaussian
models with graph $\cS$.
\end{lemma}

\begin{proof}
We drop the index $\theta$: the quantities below are functions of
$\theta \in \Theta_{\cS}$, and, unless we say otherwise,
for all $\theta \in \Theta_{\cS}$, the identities between them hold at
$\theta$. Recall from \eqref{eq:regressions} that $C$ is the
coefficient of $T$ in the regression of $Z$ on $T$, and that $A$ and
$B$ are the coefficients of $T$ and $Z$ in the regression of $Y$ on
$T$ and $Z$. For all nodes $U$ and $S \subseteq O \setminus \{U\}$,
we write $\var(U \mid S) = \cov(U, U \mid S)$ for
the partial variance of $U$ given $S$.

No treatment has a child, so no directed path leaves a treatment, and
$\tau = 0$. Hence, by \zcref[S]{lem:gauss}, $\phi_Z$ is identifying
relative to the linear Gaussian models with graph $\cS$ if and only
if, for all $\theta \in \Theta_{\cS}$, $B C=0$.
The treatments in $T \setminus \{T_0\}$ have no edges, so they are
$m$-separated from all other nodes, and, by \zcref[S]{lem:reg}(b), uncorrelated
with them. As $p$ is normal, they are independent of
$(T_0, Z, Y)$, so $E(Z \mid T) = E(Z \mid T_0)$ and
$E(Y \mid T, Z) = E(Y \mid T_0, Z)$.
Therefore, the columns of $A$ and $C$ for $T \setminus \{T_0\}$ vanish, and
their columns for $T_0$, together with $B$, are the
coefficients of the same regressions with $T_0$ in place of $T$.
So only the column of $B C$ for
$T_0$ can be non-zero, so we may assume from now on
that $T_0$ is the only treatment.

By the tower property and the regression of $Z$ on $T_0$,
\begin{align*}
  E(Y \mid T_0) &= E\{E(Y \mid T_0, Z) \mid T_0\} \\
  &= \mu_Y + A (T_0 - \mu_{T_0}) + B \{E(Z \mid T_0) - \mu_Z\} \\
  &= \mu_Y + (A + B C)(T_0 - \mu_{T_0}).
\end{align*}
So $A + B C$ is the coefficient of the regression of $Y$ on $T_0$,
that is, $\cov(Y, T_0) / \var(T_0)$. By the Frisch-Waugh-Lovell
theorem, as in the proof of \zcref[S]{lem:reg}(a),
$A = \cov(Y, T_0 \mid Z) / \var(T_0 \mid Z)$. Therefore
\begin{equation}\label{eq:bc}
  B C = \frac{\cov(Y, T_0)}{\var(T_0)}
  - \frac{\cov(Y, T_0 \mid Z)}{\var(T_0 \mid Z)},
\end{equation}
and both denominators are positive.

Suppose, for a contradiction, that $\phi_Z$ is identifying
relative to the linear Gaussian models with graph $\cS$, so
that, for all $\theta \in \Theta_{\cS}$, $B C =0$.
Since both denominators are positive, multiplying~\eqref{eq:bc}
by them shows that, for all $\theta \in \Theta_{\cS}$,
\begin{equation}\label{eq:sink}
  \cov(Y, T_0) \var(T_0 \mid Z) = \cov(Y, T_0 \mid Z) \var(T_0).
\end{equation}
We show that this fails by tracking how both sides depend
on the variance $\omega_{T_0}$ of $T_0$ given its parents.

As $T_0$ has no child in $\cS$, we can take $T_0$ last in the order
of the proof of \zcref[S]{lem:gauss}. Then the joint distribution of the other
nodes does not involve $\omega_{T_0}$, and the residual
\[
  \varepsilon_{T_0} = T_0 - P, \quad \quad
  P = \alpha_{T_0} + \sum_{U \in \pa(T_0)} \lambda_{U T_0} U,
\]
is distributed as $\mathcal{N}(0, \omega_{T_0})$ independently of them,
and hence of $(P, Z, Y)$, which are functions of them. So, as
$T_0 = P + \varepsilon_{T_0}$,
\[
  \cov(Y, T_0) = \cov(Y, P), \quad \cov(Z, T_0) = \cov(Z, P), \quad
  \var(T_0) = \var(P) + \omega_{T_0},
\]
and, extending the definition of partial covariances to $P$,
\[
  \cov(Y, T_0 \mid Z) = \cov(Y, P \mid Z), \quad \quad
  \var(T_0 \mid Z) = \var(P \mid Z) + \omega_{T_0}.
\]
Substituting into \eqref{eq:sink} gives
\[
  \cov(Y, P) (\var(P \mid Z) + \omega_{T_0})
  = \cov(Y, P \mid Z) (\var(P) + \omega_{T_0}),
\]
where the covariances and variances of $P$ do not involve
$\omega_{T_0}$. Fixing all parameters other than $\omega_{T_0}$,
both sides are affine functions of $\omega_{T_0}$ that agree on
$(0, \infty)$. So the coefficients of $\omega_{T_0}$ give
$\cov(Y, P) = \cov(Y, P \mid Z)$, and then the constant terms give
$\cov(Y, P) (\var(P) - \var(P \mid Z)) = 0$. By the identities
above, in terms of $T_0$, these read, for all $\theta \in \Theta_{\cS}$,
\begin{equation}\label{eq:sink-cov}
  \cov(Y, T_0 \mid Z) = \cov(Y, T_0),
\end{equation}
\begin{equation}\label{eq:sink-var}
  \cov(Y, T_0) (\var(T_0) - \var(T_0 \mid Z)) = 0.
\end{equation}

By (b), $T_0$ is $m$-connected to an outcome $Y_0$ given $\emptyset$
or given $Z$, so, by \zcref[S]{lem:reg}(b), for almost all $\theta \in \Theta_{\cS}$,
$\cov(Y_0, T_0) \neq 0$ or $\cov(Y_0, T_0 \mid Z) \neq 0$, and hence,
by \eqref{eq:sink-cov}, $\cov(Y_0, T_0) \neq 0$.
By (a), $T_0$ is $m$-connected to a mediator $Z_1$, so, by
\zcref[S]{lem:reg}(b), for almost all $\theta \in \Theta_{\cS}$, $\cov(Z_1, T_0) \neq 0$,
so $\cov(Z, T_0) \neq 0$ and
\[
  \var(T_0) - \var(T_0 \mid Z) = \cov(T_0, Z) \Sigma_{Z Z}^{-1} \cov(Z, T_0) > 0,
\]
as $\Sigma_{Z Z}$, the covariance matrix of $Z$, is positive definite.
So, for almost all $\theta \in \Theta_{\cS}$,
both factors of the entry of \eqref{eq:sink-var} for $Y_0$ are
non-zero, and so is their product. As $\Theta_{\cS}$ is not a null set,
this product is non-zero at some $\theta \in \Theta_{\cS}$,
which contradicts~\eqref{eq:sink-var}. Therefore, even though $\tau = 0$,
$B C$ does not vanish for all $\theta \in \Theta_{\cS}$,
and hence $\phi_Z$ is not identifying relative to the linear
Gaussian models with graph $\cS$. This concludes the proof of
\zcref[S]{lem:sink}.
\end{proof}

We can now use these results to prove \zcref[S]{prop:necessity}, by
showing that, if a condition of the non-iterative criterion fails,
then $\Pi(\cG)$ contains a path $\rho$ such that, for all realizations
$\cS$ of $\rho$, $\phi_Z$ is not identifying relative to the linear
Gaussian models with graph $\cS$, and hence not relative to those
with graph $\cD$. We first do so when (G2) fails, which implies
that (N2) fails (\zcref[S]{sec:complete}).

\begin{proof}[of {\zcref[S]{prop:necessity}}]
We treat (G2) and (N1)--(N4) in turn. Recall from~\eqref{eq:regressions}
that $C_\theta$ is the coefficient of $T$ in the regression of $Z$
on $T$, $A_\theta$ and $B_\theta$ are those of $T$ and $Z$ in the
regression of $Y$ on $T$ and $Z$, and $\tau_\theta$ is the matrix of
total effects of $T$ on $Y$. Recall also that $\cH$ is $\Pi(\cG)$
without the $T$-headed outcome edges, and that $T_{\ots Y}$
is the set of treatments that are endpoints of $T$-headed outcome edges.

By \zcref[S]{lem:gauss}, and as $\Theta_{\cS}$ is not a null set, $\phi_Z$ is
not identifying relative to the linear Gaussian models with graph
$\cS$ if, for almost all $\theta \in \Theta_{\cS}$,
$B_\theta C_\theta \neq \tau_\theta$.

\paragraph{Step 1: condition (G2).} Suppose that (G2) fails.
By \zcref[S]{lem:proj}, it fails in $\inn{\Pi(\cG)}{T}$ too, so, by \zcref[S]{lem:paths}(b),
$\Pi(\cG)$ contains an edge $T_0 \to Y_0$ or a path
$\rho = T_0 \to Z_1 \leftrightarrow \cdots \leftrightarrow Z_k \ots Y_0$, with $T_0 \in T$,
$Z_1, \dots, Z_k \in Z$, $Y_0 \in Y$, and $k \geq 1$.

First, suppose that $\Pi(\cG)$ contains an edge $T_0 \to Y_0$ from a
treatment to an outcome. Let $\cS$ be a realization of this edge, that
is, a directed path $\pi$ of $\cD$ from $T_0$ to $Y_0$ through extra
nodes. The mediators have no edges in $\cS$, so they are $m$-separated
from the treatments given all sets. By \zcref[S]{lem:reg}, for all
$\theta \in \Theta_{\cS}$, $C_\theta = 0$, and hence $B_\theta C_\theta = 0$.
However, $\pi$ is the only directed path of $\cS$, so
$(\tau_\theta)_{Y_0 T_0}$ is the product of the coefficients of the
edges of $\pi$, and hence, for almost all $\theta \in \Theta_{\cS}$,
$(\tau_\theta)_{Y_0 T_0} \neq 0$. Therefore, $\phi_Z$ is not identifying
relative to the linear Gaussian models with graph $\cS$.

Otherwise, $\Pi(\cG)$ contains no edge from a treatment to an outcome,
and it contains $\rho$. Let $\cS$ be a realization of $\rho$. By
\zcref[S]{lem:realization}(b) and (c), all edges of $\cS$ at $T_0$ are out of
$T_0$, the mediators $Z_1, \dots, Z_k$ have no child, and the role
nodes that are not on $\rho$ have no edges. Therefore $\cS$ has no
directed path from a treatment to an outcome. Indeed, the treatments
and outcomes other than $T_0$ and $Y_0$ have no edges, so such a path
would go from $T_0$ to $Y_0$. Its interior nodes would have children,
so they would be extra nodes, and the path would yield an edge
$T_0 \to Y_0$ in $\Pi(\cD, T \sqcup Y \sqcup Z)=\Pi(\cG)$, which we
exclude in this case. Hence, for
all $\theta \in \Theta_{\cS}$, $\tau_\theta = 0$.

Moreover, $T \perp Y$ in $\cS$. Indeed, a path of $\cS$ between a
treatment and an outcome goes from $T_0$ to $Y_0$ and starts with an
edge out of $T_0$. If it is open given $\emptyset$, it has no collider,
so it is directed, which we have excluded. Hence, by \zcref[S]{lem:reg}(b), for
all $\theta \in \Theta_{\cS}$, $\cov_\theta(Y, T) = 0$. By the tower property
and~\eqref{eq:regressions},
\[
  E_\theta(Y \mid T) = \mu_Y + (A_\theta + B_\theta C_\theta)(T - \mu_T),
\]
so $A_\theta + B_\theta C_\theta$ is the coefficient of the regression of
$Y$ on $T$, that is, $\cov_\theta(Y, T) \Sigma_{T T}^{-1} = 0$. Therefore,
$B_\theta C_\theta = -A_\theta$.

By \zcref[S]{lem:reg}(a), $(A_\theta)_{Y_0 T_0}$ vanishes exactly when the
partial covariance of $Y_0$ and $T_0$ given the other regressors,
$(T \setminus \{T_0\}) \sqcup Z$, does. This set contains the colliders
$Z_1, \dots, Z_k$ of $\rho$ and no other node of $\rho$, so, by
\zcref[S]{lem:realization}(a), $T_0$ and $Y_0$ are $m$-connected given it in
$\cS$, and, by \zcref[S]{lem:reg}(b), for almost all $\theta \in \Theta_{\cS}$,
this partial covariance is non-zero. Hence, for almost all
$\theta \in \Theta_{\cS}$, so is the entry for $Y_0$ and $T_0$ of
$B_\theta C_\theta - \tau_\theta = -A_\theta$, and
$\phi_Z$ is not identifying relative to the linear Gaussian
models with graph $\cS$.

\paragraph{Step 2: condition (N1).} Suppose that (N1) fails.
By \zcref[S]{lem:paths}(a), some open proper back-door path of $\cH$ goes from a
treatment $T_0$ to an outcome. Cut at its first outcome
$Y_0$, the path is not a single edge, as an edge between
$T_0$ and $Y_0$ with an arrowhead at $T_0$ is a $T$-headed outcome edge,
which $\cH$ does not contain. So the path has interior nodes, and these
are neither treatments (since the path is proper) nor outcomes
(the path was cut at the first one); they are mediators.
As $\cH \subseteq \Pi(\cG)$, it is a path of $\Pi(\cG)$ as well.
Let $\rho$ be this path, from $T_0$ to $Y_0$, and let $\cS$ be a
realization of $\rho$.
The edge of $\rho$ at $T_0$ has an arrowhead
at $T_0$, and $\rho$ contains no other treatment, so, by
\zcref[S]{lem:realization}(b) and (c), $T_0$ has no child in $\cS$ and
the other treatments have no edges.
By \zcref[S]{lem:realization}(a), with $C=\emptyset$, $T_0$ is $m$-connected
to the mediator after it on $\rho$, and, as $\rho$ has no collider,
to $Y_0$. Then, by \zcref[S]{lem:sink}, $\phi_Z$ is not identifying
relative to the linear Gaussian models with graph $\cS$.

\paragraph{Step 3: condition (N2).}
Suppose that (N2) fails, that is, some path of $\cH$ from a treatment
to an outcome is open given $Z$. Let $Y_0$ be its first outcome
and $T_0$ its last treatment before $Y_0$, and cut it from $T_0$ to
$Y_0$. The interior nodes of this path are mediators,
and since $Z$ does not contain non-colliders (otherwise the path would
not be open), these are colliders.

If the first edge is out of $T_0$, the path is
$T_0 \to Y_0$ or $T_0 \to Z_1 \leftrightarrow \cdots \leftrightarrow Z_k \ots Y_0$,
so (G2) fails in $\inn{\Pi(\cG)}{T}$ by \zcref[S]{lem:paths}(b),
hence in $\inn{\cG}{T}$ by \zcref[S]{lem:proj}, and Step~1
shows that $\phi_Z$ is not identifying relative
to the linear Gaussian models with graph $\cD$.

Otherwise, the first edge of the path has an arrowhead at $T_0$.
This edge does not join $T_0$ to $Y_0$, since it would then be
a $T$-headed outcome edge, which $\cH$ does not contain. So it joins $T_0$
to a collider, with arrowheads at both ends. The path is therefore
$\rho=T_0 \leftrightarrow Z_1 \leftrightarrow \cdots \leftrightarrow Z_k \ots Y_0$, with $k \geq 1$.
Let $\cS$ be a realization of $\rho$. As $T_0$ is the only treatment
on $\rho$, by \zcref[S]{lem:realization}(b) and (c), $T_0$ has no child in $\cS$
and the other treatments have no edges. By \zcref[S]{lem:realization}(a),
$T_0$ is $m$-connected to $Z_1$, and, as $Z$ contains the colliders of
$\rho$, $T_0$ and $Y_0$ are $m$-connected given $Z$. Therefore,
by \zcref[S]{lem:sink}, $\phi_Z$ is not identifying relative to the
linear Gaussian models with graph $\cS$.

\paragraph{Step 4: condition (N3).}
Suppose that (N3) fails. Then, by \zcref[S]{lem:paths}(a), some open proper
back-door path $\pi$ of $\Pi(\cG)$ goes from a treatment $T_0 \in T_{\ots Y}$
to a mediator. Let $Z_0$ be the first mediator on $\pi$, and let $e$ be
a $T$-headed outcome edge between $T_0$ and an outcome $Y_0$.
If the part of $\pi$ from $T_0$ to $Z_0$ is a single edge,
$T_0 \ots Z_0$, let $\rho=Z_0 \sto T_0 \ots Y_0$, formed by this
edge and $e$. Otherwise, let $\rho$ be the part from $T_0$ to $Z_0$.
The interior nodes of $\rho$ are neither treatments, as $\pi$ is
proper, nor mediators, as $Z_0$ is the first
one, so they are outcomes. Let $\cS$ be a realization
of $\rho$. In both cases, all edges of $\rho$ at $T_0$ have
an arrowhead at $T_0$, and $T_0$ is the only treatment on
$\rho$. So $T_0$ has no child in $\cS$ and the other treatments
have no edges.
By \zcref[S]{lem:realization}(a), $T_0$ is $m$-connected to $Z_0$, and
to an outcome adjacent to $T_0$ on $\rho$. Then, by \zcref[S]{lem:sink},
$\phi_Z$ is not identifying relative to the linear Gaussian
models with graph $\cS$.

\paragraph{Step 5: condition (N4).}
Suppose that (N4) fails, that is, $\Pi(\cG)$ contains a path
$\rho=Z_0 \sto T_1 \leftrightarrow \cdots \leftrightarrow T_k \ots Y_0$, and let $\cS$ be a realization.
All edges of $\rho$ at $T_1, \dots, T_k$ have arrowheads there, and the
other treatments are not on $\rho$. So no treatment has a child in $\cS$,
and $\tau_\theta=0$. The mediators other than $Z_0$ have no edges,
so they are $m$-separated from $T_1$ given $T \setminus \{T_1\}$, and,
by \zcref[S]{lem:reg}, their entries in the column of $T_1$ in $C_\theta$
vanish. Therefore,
\[
  (B_\theta C_\theta)_{Y_0 T_1} = (B_\theta)_{Y_0 Z_0} (C_\theta)_{Z_0 T_1}.
\]
For almost all $\theta \in \Theta_{\cS}$, both factors are non-zero.
Indeed, by \zcref[S]{lem:reg}, if the two nodes of an entry of $B_\theta$
or $C_\theta$ are $m$-connected given the other regressors of
its regression, then, for almost all $\theta \in \Theta_{\cS}$,
the entry is non-zero. For $(B_\theta)_{Y_0 Z_0}$,
the other regressors are $T \sqcup (Z \setminus \{Z_0\})$. This
set contains the colliders $T_1, \dots, T_k$ of $\rho$
and no other node of $\rho$, so, by \zcref[S]{lem:realization}(a), $Z_0$ and $Y_0$
are $m$-connected given it in $\cS$. For $(C_\theta)_{Z_0 T_1}$,
the other regressors are $T \setminus \{T_1\}$. The edge $Z_0 \sto T_1$
of $\rho$ has no collider and no node in this set, so,
by \zcref[S]{lem:realization}(a), $Z_0$ and $T_1$ are $m$-connected given
it in $\cS$. Hence, for almost all $\theta \in \Theta_{\cS}$, both factors,
and so their product, are non-zero. Since, for all $\theta \in \Theta_{\cS}$,
$\tau_\theta=0$, $\phi_Z$ is not identifying relative to
the linear Gaussian models with graph $\cS$.
This concludes the proof of \zcref[S]{prop:necessity}.
\end{proof}

Since condition (G2) of \zcref[S]{def:wr} is necessary and implies condition (P1)
of \zcref[S]{def:pearl} (\zcref[S]{sec:criteria}), (P1) is necessary as well, as
\citet[Theorem~3.1]{Wu2026} show.

\appsection{From the non-iterative to the reduced criterion}\label{app:sufficiency}

We prove \zcref[S]{prop:sufficiency}, that is, if $Z$ satisfies
the non-iterative criterion, then all reductions of $Z$ satisfy
the reduced criterion. The rules of \zcref[S]{def:rules} and
conditions (G1) and (G2) of \zcref[S]{def:wr} are $m$-separations
among the role nodes, so, by \zcref[S]{lem:proj}, they hold
in $\cG$, $\out{\cG}{T}$, or $\inn{\cG}{T}$ if and only if they hold
in $\Pi(\cG)$, $\out{\Pi(\cG)}{T}$, or $\inn{\Pi(\cG)}{T}$. We therefore
work with $\Pi(\cG)$, whose nodes are the role nodes, and recall
that $\cH$ is $\Pi(\cG)$ without the $T$-headed outcome edges.

The proof of \zcref[S]{prop:sufficiency} rests on two lemmas. The first
shows that, under (N3) and (N4), deleting the $T$-headed outcome edges
does not change which mediators the rules remove.

\begin{lemma}[$T$-headed outcome edges do not affect the rules]\label{lem:edges}
Suppose that $Z$ satisfies (N3) and (N4). Then, for all
$M \subseteq Z$ and $Z_0 \in M$,
\[
  Z_0 \perp Y \mid T \sqcup (M \setminus \{Z_0\}) \text{ in } \Pi(\cG)
  \quad \Longleftrightarrow \quad
  Z_0 \perp Y \mid T \sqcup (M \setminus \{Z_0\}) \text{ in } \cH,
\]
\[
  T \perp Z_0 \mid M \setminus \{Z_0\} \text{ in } \Pi(\cG)
  \quad \Longleftrightarrow \quad
  T \perp Z_0 \mid M \setminus \{Z_0\} \text{ in } \cH.
\]
\end{lemma}

\begin{proof}
Deleting edges preserves $m$-separation (\zcref[S]{app:graphs}), so
both separations carry over from $\Pi(\cG)$ to $\cH$. The converse
says that the $T$-headed outcome edges never create a connection that
matters to the rules. We prove this by contraposition: if a
separation fails in $\Pi(\cG)$, it fails in $\cH$. By \zcref[S]{lem:walks},
a separation fails if and only if some walk is connecting given
the conditioning set. So it suffices to show that a walk of $\Pi(\cG)$
that is connecting for one of the two separations can be shortened
to one that uses no $T$-headed outcome edge. The shortened walk is a walk
of $\cH$ with the same colliders and non-colliders, so it is
connecting given the set in $\cH$.
We treat the conditions of rule A and rule B separately.

\paragraph{Rule A.} Let $\omega$ be a walk of $\Pi(\cG)$ from
$Z_0$ to an outcome that is connecting given $T \sqcup (M \setminus \{Z_0\})$.
Its part up to its first occurrence of an outcome is still connecting
given $T \sqcup (M \setminus \{Z_0\})$, so we may assume that its last
node $Y_0$ is its only occurrence of an outcome.
A $T$-headed outcome edge
has an outcome as an endpoint, so $\omega$ can use one only as
its last edge, between a treatment and $Y_0$. Suppose that it does,
and let $Z_1$ be the last node of $\omega$ before $Y_0$
that is not a treatment.
The mediator $Z_0$ is such a node, so $Z_1$ exists. As $Y_0$ is the
only outcome on $\omega$, $Z_1$ is not an outcome, so it is a mediator.
Let $T_1, \dots, T_k$ be the treatments between $Z_1$ and $Y_0$
on $\omega$, where $k \geq 1$ because the last edge of $\omega$ is a
$T$-headed outcome edge, so that the node before $Y_0$ is a
treatment. They are interior nodes of $\omega$ in the conditioning set,
so they are colliders. Hence the edges between consecutive ones are
bidirected, the edge between $Z_1$ and $T_1$ has an arrowhead at $T_1$,
and $\omega$ ends with
\[
  Z_1 \sto T_1 \leftrightarrow \cdots \leftrightarrow T_k \ots Y_0.
\]
Removing the part between two occurrences of the same
treatment keeps this form, so $\Pi(\cG)$ contains such a path
with distinct treatments, against (N4). Hence the shortened
walk $\omega$ uses no $T$-headed outcome edge.

\paragraph{Rule B.} Let $\omega$ be a walk of $\Pi(\cG)$ from
$Z_0$ to a treatment that is connecting given $M \setminus \{Z_0\}$.
As for rule A, with treatments and outcomes swapped, we may assume
that its last node $T_0$ is its only occurrence of a treatment,
so that $\omega$ can use a $T$-headed outcome edge only as its last edge,
with an arrowhead at $T_0$. Suppose that it does,
so that $T_0 \in T_{\ots Y}$,
and let $Z_1$ be the last mediator on $\omega$,
which exists since $\omega$ starts at $Z_0$. The nodes between
$Z_1$ and $T_0$ are neither mediators nor treatments, so they
are outcomes. They do not lie in the conditioning set, so they
are non-colliders. Read from $T_0$, the part of $\omega$ between
$T_0$ and $Z_1$ therefore has no collider, its first edge
has an arrowhead at $T_0$, and it contains no other treatment.
So it is an open proper back-door walk from $T_0$ to the mediator $Z_1$,
against (N3) by \zcref[S]{lem:paths}(a). Hence the shortened walk $\omega$
uses no $T$-headed outcome edge. This concludes the proof of \zcref[S]{lem:edges}.
\end{proof}

The second lemma shows that an irreducible
set of mediators satisfies (G1) under (N1) and (N2).
We state it for a general graph $\cF$,
as we apply it to a projection of $\cH$.

\begin{lemma}[Irreducible sets that separate $T$ from $Y$ satisfy (G1)]\label{lem:irreducible}
Let $\cF$ be an acyclic directed mixed graph over the union
of disjoint sets $T$, $M$, and $Y$, such that
\begin{enumerate}[label=(H\arabic*)]
  \item $T \perp Y$ in $\out{\cF}{T}$;
  \item $T \perp Y \mid M$ in $\cF$; and
  \item for all $M_0 \in M$, neither
    $M_0 \perp Y \mid T \sqcup (M \setminus \{M_0\})$ nor
    $T \perp M_0 \mid M \setminus \{M_0\}$ holds in $\cF$, that is,
    $M$ is irreducible in $\cF$.
\end{enumerate}
Then $T \perp M$ in $\out{\cF}{T}$.
\end{lemma}

\begin{proof}
Call a node outside $T$ reached if some open proper back-door walk from a
treatment ends at it. By \zcref[S]{lem:paths}(a), (H1) says that no outcome is
reached, and we have to show that no mediator is. We proceed in
four steps. Step~1 uses irreducibility to show that, for all
mediators $M_0$, some path from a treatment to an outcome
through mediators has $M_0$ as non-collider.
By Step~2, all reached mediators have a directed path to
a treatment. Climbing this path backwards from the treatment, an
open proper back-door walk arrives at the mediator through an edge with a
tail there, so it can leave along all edges at the mediator without
creating a collider. Hence reached mediators pass reachability on
to all nodes outside $T$ that share an edge with them (Step~3).
Along the path of Step~1, reachability then spreads from a reached
mediator to an outcome, against (H1) (Step~4).

\paragraph{Step~1.} For all $M_0 \in M$, some path from a
treatment to an outcome has only mediators as interior nodes and
$M_0$ as a non-collider. We call such a path a witness for $M_0$.
To find one, write $S = M \setminus \{M_0\}$. First, $T$ and $Y$ are
$m$-connected given $S$. Otherwise, by weak transitivity
(\zcref[S]{lem:properties}(d)), $T \perp Y \mid S$ and (H2), which reads
$T \perp Y \mid S \sqcup \{M_0\}$, give $T \perp M_0 \mid S$ or
$M_0 \perp Y \mid S$. The first contradicts (H3). The second gives,
with (H2), $Y \perp T \sqcup \{M_0\} \mid S$ by contraction
(\zcref[S]{lem:properties}(b)), and then $Y \perp M_0 \mid T \sqcup S$ by weak
union (\zcref[S]{lem:properties}(a)), which contradicts (H3) as well. So some
path from a treatment to an outcome is open given $S$. Its part
from its last treatment before its first outcome to this outcome is
open given $S$ too, and its interior nodes are neither treatments
nor outcomes, so they are mediators. By (H2), this part is blocked
given $M = S \sqcup \{M_0\}$. Its colliders lie in
$\an(S) \subseteq \an(M)$, so one of its non-colliders lies in $M$.
As none lies in $S$, this non-collider is $M_0$, and the part is a
witness for $M_0$.

\paragraph{Step~2.} For all reached mediators $M_0$, some
directed path goes from $M_0$ to a treatment through mediators.
As $M_0$ is a non-collider on a witness for $M_0$, one of its two
edges there has a tail at $M_0$, so it is an edge $M_0 \to X$. If $X$
is a treatment, this edge is the path. Otherwise, appending
$M_0 \to X$ to an open proper back-door walk that ends at $M_0$ gives an
open proper back-door walk that ends at $X$: the new edge makes $M_0$ a
non-collider, and $X$ is not a treatment. So $X$ is reached, and,
by (H1), it is not an outcome, so it is a mediator. Repeating this
from $X$ gives a directed walk $M_0 \to X \to \cdots$, which we extend
as long as its last node is a mediator. By acyclicity, it is a
directed path, so it stops, and it can stop only at a treatment.

\paragraph{Step~3.} For all reached mediators $M_0$, all nodes
outside $T$ that share an edge with $M_0$ are reached. Let $B \notin T$
be such a node, and $e$ an edge between $M_0$ and $B$. If $e$ is
$M_0 \to B$, appending it to an open proper back-door walk that ends at $M_0$
gives one that ends at $B$, as in Step~2. Otherwise, $e$ has an
arrowhead at $M_0$. Read the directed path of Step~2 backwards from
its treatment $T_1$, and follow it by $e$:
\[
  T_1 \leftarrow \cdots \leftarrow M_0 \ots B.
\]
This walk starts with an arrowhead at $T_1$, and $T_1$ is its only
treatment. Its interior nodes are the nodes of the directed path
other than $T_1$, and all of them have a tail on their edge towards
$T_1$, so they are non-colliders. Hence the walk is an open
proper back-door walk, and $B$ is reached.

\paragraph{Step~4.} Suppose that some mediator $M_0$ is reached,
and take a witness for $M_0$. Its part from $M_0$ to its outcome
$Y_0$ contains no treatment, and its nodes other than $Y_0$ are
mediators. By Step~3, if one of these mediators is reached, so is
the next node of the part. As $M_0$ is reached, all nodes of the
part are reached, including $Y_0$. This contradicts (H1), so no
mediator is reached, which concludes the proof of \zcref[S]{lem:irreducible}.
\end{proof}

The proof of \zcref[S]{prop:sufficiency} combines the two lemmas. It
first uses \zcref[S]{lem:edges} to transfer a reduction of $Z$ from $\Pi(\cG)$
to $\cH$, and shows that the removals preserve the separation of (N2),
which gives (G2) for the last set of the reduction. It then applies
\zcref[S]{lem:irreducible} to this set to obtain (G1) in $\cH$, and lifts (G1)
to $\Pi(\cG)$ with (N3).

\begin{proof}[of {\zcref[S]{prop:sufficiency}}]
Let $Z = Z^{(0)} \supsetneq \cdots \supsetneq Z^{(m)}$ be a reduction
of $Z$. We have to show that $T \perp Z^{(m)}$ in $\out{\Pi(\cG)}{T}$,
which is (G1), and that $T \perp Y \mid Z^{(m)}$ in $\inn{\Pi(\cG)}{T}$,
which is (G2).

We first move the reduction to $\cH$ and show (G2). By \zcref[S]{lem:edges},
which applies by (N3) and (N4), for all $M \subseteq Z$, rules A
and B remove the same mediators from $M$ in $\Pi(\cG)$ and in $\cH$.
So all removals of the reduction are removals in $\cH$, and $Z^{(m)}$
is irreducible in $\cH$. These removals preserve the separation in (N2).
Indeed, let rule A or rule B remove $Z_0$ from $M$ in $\cH$, write
$M'=M \setminus \{Z_0\}$, and suppose that $T \perp Y \mid M$ in $\cH$.
If rule A removes $Z_0$, then $Y \perp Z_0 \mid T \sqcup M'$ and
$Y \perp T \mid M' \sqcup \{Z_0\}$ give $Y \perp T \sqcup \{Z_0\} \mid M'$
by intersection (\zcref[S]{lem:properties}(c)). If rule B removes $Z_0$, then
$T \perp Z_0 \mid M'$ and $T \perp Y \mid M' \sqcup \{Z_0\}$ give
$T \perp Y \sqcup \{Z_0\} \mid M'$ by contraction (\zcref[S]{lem:properties}(b)).
In both cases, decomposition (\zcref[S]{lem:properties}(a)) gives
$T \perp Y \mid M'$. Starting from (N2), we obtain
$T \perp Y \mid Z^{(m)}$ in $\cH$ along the reduction.
As $\inn{\Pi(\cG)}{T}$ has no edge with an arrowhead at a treatment,
and hence no $T$-headed outcome edge, it is $\cH$
without some edges (\zcref[S]{sec:complete}), and, as deleting edges
preserves $m$-separations, (G2) follows.

Next, we show (G1) in $\cH$, that is, $T \perp Z^{(m)}$ in $\out{\cH}{T}$,
with \zcref[S]{lem:irreducible}. This lemma needs a graph whose nodes are
treatments, mediators, and outcomes only, but the removed mediators
are still nodes of $\cH$. So let $W = T \sqcup Y \sqcup Z^{(m)}$ and
$\cF = \Pi(\cH, W)$. By \zcref[S]{lem:proj}(c), $\out{\cF}{T} = \Pi(\out{\cH}{T}, W)$,
so, by \zcref[S]{lem:proj}(b), $m$-separations among the nodes of $W$ hold
in $\cF$ or $\out{\cF}{T}$ if and only if they hold in $\cH$ or $\out{\cH}{T}$,
respectively. Hence, with $M = Z^{(m)}$, $\cF$ satisfies (H1) by (N1),
(H2) because $T \perp Y \mid Z^{(m)}$ in $\cH$, and (H3) because
$Z^{(m)}$ is irreducible in $\cH$. \zcref[S]{lem:irreducible} gives
$T \perp Z^{(m)}$ in $\out{\cF}{T}$, and hence in $\out{\cH}{T}$.

Finally, we lift (G1) to $\Pi(\cG)$. Suppose that it fails. By
\zcref[S]{lem:paths}(a), some open proper back-door path of $\Pi(\cG)$ goes from
a treatment $T_0$ to $Z^{(m)}$. If $T_0 \in T_{\ots Y}$, this
path contradicts (N3) by \zcref[S]{lem:paths}(a), as $Z^{(m)} \subseteq Z$.
Otherwise, the path contains no $T$-headed outcome edge, since such
an edge has a treatment in $T_{\ots Y}$ as an endpoint, and $T_0$
is the only treatment on the path. So it is an open proper back-door
path of $\cH$, and, by \zcref[S]{lem:paths}(a), it contradicts $T \perp Z^{(m)}$
in $\out{\cH}{T}$. This concludes the proof of \zcref[S]{prop:sufficiency}.
\end{proof}

\appsection{Checking the criteria by graph searches}\label{app:cifly}
We now show how to check both criteria efficiently.
Many graphical conditions state that a graph contains no
walk of a certain kind, for instance no walk between two sets
that is connecting given a third. Such a condition holds
if and only if a search of the graph for these walks
finds none. In their CIfly framework,
\citet[Theorem~3]{Wienobst2025}
specify such searches by rule tables, which we recall below,
and show that all of them take time linear in the
number of nodes and edges in
the graph. So, to check a criterion in linear time, it
suffices to show that its conditions fail if and only
if $\cG$ contains a walk of a kind that a rule table
can search for.
The conditions of the non-iterative criterion
(\zcref[S]{def:noniter}), however, concern $\Pi(\cG)$, and
computing $\Pi(\cG)$ is as hard as Boolean matrix
multiplication \citep[Section~6.2]{Wienobst2025}. We
therefore restate these conditions on walks of $\cG$
(\zcref[S]{prop:noniter-walks}).
Unlike the conditions of \zcref[S]{def:noniter}, which can be
checked only after computing $\Pi(\cG)$, these walk
conditions refer to $\cG$ itself, so a walk that
violates one of them shows which parts of the given
graph make the formula fail (\zcref[S]{ex:walks}).
We give rule tables that search for these walks
(\zcref[S]{thm:tables}), so that they can be checked
in linear time. We then show that these searches
also decide the reduced criterion (\zcref[S]{def:reduced}),
and that a reduction (\zcref[S]{def:reduction}) can be computed
in polynomial time (\zcref[S]{prop:reduction-poly}).
Throughout, $p$ and $m$ are the numbers of nodes and edges
of $\cG$.

\paragraph{Walks of $\cG$ and of $\Pi(\cG)$.}
We call a walk of $\cG$ a piece if its endpoints are role nodes
and its interior nodes are extra nodes. All walks of $\cG$ between
role nodes break up at their interior role nodes into pieces.
The paths that yield edges of $\Pi(\cG)$ are
pieces, and a piece yields an edge of $\Pi(\cG)$ if it is a path
without collider. It then has the marks of this edge at both ends,
where the mark of an edge at one of its nodes is its tail or its
arrowhead there. The following lemma shows that replacing edges by
pieces turns connecting walks of $\Pi(\cG)$ between role nodes into
connecting walks of $\cG$, and that replacing pieces by edges turns
them back.

\begin{lemma}[Connecting walks of $\Pi(\cG)$ and of $\cG$]\label{lem:pieces}
Let $S \subseteq T \sqcup Y \sqcup Z$, let $A$ and $B$
be distinct role nodes, and let $C$ be a set of role nodes
that contains neither $A$ nor $B$. Then $\Pi(\cG)$ contains
a walk from $A$ to $B$ that is connecting given $S$ and whose
interior nodes lie in $C$ if and only if $\cG$ contains a
walk from $A$ to $B$ that is connecting given $S$ and
whose interior role nodes lie in $C$. This remains true
if both walks must, in addition, have an interior role
node, or have a given mark at $B$, or both.
\end{lemma}

\begin{proof}
We move along walks in both directions, replacing edges of $\Pi(\cG)$
by paths of $\cG$ that yield them, and pieces by edges.

\paragraph{From $\Pi(\cG)$ to $\cG$.} Let $\omega$ be
a walk of $\Pi(\cG)$ as in the lemma. Replacing all edges of
$\omega$ by paths of $\cG$ that yield them gives a walk of
$\cG$ from $A$ to $B$, which passes through the nodes of
$\omega$ in the same order, with extra nodes in between.
By the definition of $\Pi(\cG)$, a path that yields an edge
has no collider, and it has the marks of the edge at both
ends. So, at the nodes of $\omega$, the edges of the new
walk have the marks of the edges of $\omega$, and these
nodes are colliders exactly where they are on $\omega$.
The extra nodes are non-colliders, and they lie outside
$S$, which contains only role nodes. So the new walk is
connecting given $S$. Its interior role nodes are the
interior nodes of $\omega$, and its last edge has the mark
of the last edge of $\omega$ at $B$.

\paragraph{From $\cG$ to $\Pi(\cG)$.} Let $\omega$ be a
walk of $\cG$ as in the lemma, with the fewest edges. We want
to replace all pieces of $\omega$ by edges of $\Pi(\cG)$ with
the same marks at their ends, which is possible if the
pieces are paths without collider between distinct nodes.
They have no collider, as the interior nodes of a piece are
extra nodes, which lie outside $S$ and are therefore
non-colliders. However, a piece may repeat an extra node, or
start and end at the same role node, as $Z_1 \leftarrow U \to Z_1$
does. In both cases, a node $V$ occurs twice on the piece.
We show that removing from $\omega$ the part of the piece
between these two occurrences gives a walk $\omega'$ as in
the lemma with fewer edges than $\omega$, against the choice
of $\omega$.

Let $\sigma$ be this part of the piece, so that $\omega'$ is
$\omega$ without $\sigma$. The interior nodes of $\sigma$ are
interior nodes of the piece, hence extra nodes, so $\sigma$
has no collider. We first show that both occurrences of $V$
are interior to $\omega$, that is, neither is its first or
last node, and that $V$ is a collider at both or at neither.
If $V$ is an extra node, it is neither $A$ nor $B$, which
are role nodes, so both occurrences are interior, and, as
$V \notin S$, $V$ is a non-collider at both. Otherwise, $V$
is a role node. If neither occurrence were interior, $\sigma$
would be all of $\omega$, and $A = V = B$. As $A \neq B$, one
occurrence is therefore interior, so $V$ is an interior role
node of $\omega$, and hence lies in $C$. As $C$ contains
neither $A$ nor $B$, $V$ is neither $A$ nor $B$, so both
occurrences are interior, and, since $\omega$ is connecting
given $S$, $V$ is a collider at both if $V \in S$, and at
neither otherwise.

We now show that $\omega'$ is as in the lemma. On $\omega'$,
the two occurrences of $V$ merge into one, which lies
between the edge of $\omega$ before $\sigma$ and the edge
after $\sigma$; these edges exist, as both occurrences are
interior. So $\omega'$ keeps the last edge of $\omega$, and,
as the interior nodes of $\sigma$ are extra nodes, it also
keeps the interior role nodes of $\omega$. All other
occurrences of nodes keep their edges, and hence whether
they are colliders. So it remains to show that $\omega'$ is
connecting given $S$, that is, that $V$ is a collider at the
merged occurrence exactly when it is at the two occurrences
on $\omega$. This holds, since $\sigma$ has arrowheads at $V$
at both ends. Indeed, if its first edge had a tail at $V$,
then $\sigma$, which has no collider, would be a directed
walk from $V$ back to $V$ (\zcref[S]{app:graphs}), against acyclicity,
and likewise, read backwards, for its last edge. So $V$ is
a collider at the first occurrence if and only if the
edge before $\sigma$ has an arrowhead at $V$, and at the
second if and only if the edge after $\sigma$ has one.
If $V$ is a collider at both occurrences, these two
edges have arrowheads at $V$, so $V$ is also a collider
at the merged occurrence. If it is not a collider at either,
the two edges have tails at $V$, so it is a non-collider
at the merged occurrence as well.
Hence $\omega'$ is connecting given $S$, and it is a
walk as in the lemma. As $\sigma$ has at least one edge,
$\omega'$ has fewer edges than $\omega$, against the choice of
$\omega$.

Hence the pieces of $\omega$ are paths without collider
between distinct nodes. Such a path yields an edge of
$\Pi(\cG)$ with its marks, which is directed if the path has a
tail at one end (\zcref[S]{app:graphs}), and bidirected otherwise.
Replacing all pieces of $\omega$ by these edges keeps the
role nodes of $\omega$ and their marks, and hence gives a walk
of $\Pi(\cG)$ as in the lemma. This concludes the proof of
\zcref[S]{lem:pieces}.
\end{proof}

With this lemma, the four conditions of the non-iterative
criterion become conditions on walks of $\cG$,
which do not refer to $\Pi(\cG)$.

\begin{proposition}[The non-iterative criterion on walks of $\cG$]\label{prop:noniter-walks}
For all $i \in \{1,2,3,4\}$, condition (N$i$) of \zcref[S]{def:noniter}
fails if and only if $\cG$ contains a walk of the following kind
(W$i$), respectively:
\begin{enumerate}[label=(W\arabic*)]
  \item a walk from an outcome to a treatment that is open,
    whose interior role nodes are mediators, and that
    contains a mediator and ends with an arrowhead at
    the treatment;
  \item a walk from an outcome to a treatment that is connecting
    given $Z$, whose interior role nodes are mediators, and that
    contains a mediator or ends with a tail at the treatment;
  \item a walk from an outcome to a mediator that consists of a
    piece from the outcome to a treatment $T_0$ that has no
    collider and ends with an arrowhead at $T_0$, followed
    by an open proper back-door walk from $T_0$ to the mediator; and
  \item a walk from an outcome to a mediator that is connecting
    given $T$, whose interior role nodes are treatments,
    and that contains a treatment.
\end{enumerate}
\end{proposition}

\begin{proof}
For all four conditions, we describe walks of $\Pi(\cG)$ that lead
to their failure, and move these walks to $\cG$ by \zcref[S]{lem:pieces}.

\paragraph{Condition (N1).} By \zcref[S]{lem:paths}(a), (N1) fails
if and only if $\cH$ contains an open proper back-door walk from a
treatment to an outcome. Cut at its first outcome, such a walk has
only mediators as interior nodes, since it is proper.
A walk of $\Pi(\cG)$ of this kind lies in $\cH$ if and only if it has
an interior node: if this is the case, none of its edges
joins a treatment and an outcome, and otherwise it is a single
edge with an arrowhead at the treatment, that is, a
$T$-headed outcome edge, which $\cH$ excludes.
So (N1) fails if and only if $\Pi(\cG)$ contains an open
back-door walk from a treatment to an outcome whose interior
nodes are mediators, with at least one. Read backwards, the
last edge of such a walk has an arrowhead at the treatment,
so, by \zcref[S]{lem:pieces} with $S = \emptyset$ and $C = Z$, this
holds if and only if $\cG$ contains a walk of the kind (W1).

\paragraph{Condition (N2).} By \zcref[S]{lem:walks}, (N2) fails if and
only if $\cH$ contains a walk from a treatment to an outcome that is
connecting given $Z$. Cut from its last treatment before its first
outcome to this outcome, such a walk has only mediators as interior
nodes. A walk of $\Pi(\cG)$ of this kind lies in $\cH$ if and only if
it has an interior node or its first edge has a tail at the
treatment: if it has an interior node, none of its edges joins a
treatment and an outcome, and otherwise it is a single edge, which
is a $T$-headed outcome edge if and only if it has an arrowhead at the
treatment. So (N2) fails if and only if $\Pi(\cG)$ contains a walk
from a treatment to an outcome that is connecting given $Z$, whose
interior nodes are mediators, and that has an interior node or whose
first edge has a tail at the treatment. Read backwards, this is a
walk as in (W2), with interior nodes in place of interior role
nodes, so, by \zcref[S]{lem:pieces} with $S = C = Z$, this holds if and only
if $\cG$ contains a walk of the kind (W2).

\paragraph{Condition (N3).} By \zcref[S]{lem:proj}(b) and~(c),
(N3) holds if and only if $T_{\ots Y} \perp Z$ in $\out{\cG}{T}$, that is,
by \zcref[S]{lem:paths}(a), if and only if $\cG$ contains no open proper back-door
walk from a treatment in $T_{\ots Y}$ to a mediator. A treatment
$T_0$ lies in $T_{\ots Y}$ if and only if $\Pi(\cG)$ contains an edge
between an outcome and $T_0$ with an arrowhead at $T_0$, that
is, by \zcref[S]{lem:pieces}, with $S=C=\emptyset$, if and only if $\cG$
contains a piece without collider from an outcome to $T_0$
whose last edge has an arrowhead at $T_0$. So (N3) fails
if and only if $\cG$ contains a walk of the kind (W3).

\paragraph{Condition (N4).} Read from $Y_0$, the paths of
(N4) are the paths of $\Pi(\cG)$ from an outcome to a mediator
that are connecting given $T$, contain a treatment, and whose
interior nodes are treatments. A walk with these properties may
repeat treatments. Its interior nodes lie in $T$, so they
are colliders, and all its edges have arrowheads at the
treatments. Hence removing the parts between two occurrences
of the same treatment keeps these properties and gives a path.
So (N4) fails if and only if $\Pi(\cG)$ contains a walk with these
properties, that is, by \zcref[S]{lem:pieces} with $S=C=T$, if and
only if $\cG$ contains a walk of the kind (W4).
This concludes the proof of \zcref[S]{prop:noniter-walks}.
\end{proof}

We can therefore read the conditions of \zcref[S]{prop:noniter-walks}
on $\cG$ itself, without computing $\Pi(\cG)$, as the following
example shows.

\begin{figure}[t]
  \centering
  \setlength{\tabcolsep}{3.5mm}
  \begin{tabular}{@{}cccc@{}}
    \begin{tikzpicture}[graph, baseline=(current bounding box.center)]
      \node (T) at (0,0) {$T$};
      \node (Z) at (1,0) {$Z$};
      \node (Y) at (2,0) {$Y$};
      \node (X1) at (0.5,-1) {$X_1$};
      \node (X2) at (1.5,1) {$X_2$};
      \draw[->] (X1) -- (T);
      \draw[->] (X1) -- (Z);
      \draw[->] (Z) -- (Y);
      \draw[->, aside] (Z) -- (X2);
      \draw[->, aside] (Y) -- (X2);
    \end{tikzpicture}
    &
    \begin{tikzpicture}[graph, baseline=(current bounding box.center)]
      \node (T) at (0,0) {$T$};
      \node (Z) at (1,0) {$Z$};
      \node (Y) at (2,0) {$Y$};
      \node (X1) at (1,-1) {$X_1$};
      \node (X2) at (1,1) {$X_2$};
      \draw[<->] (T) -- (X1);
      \draw[->] (X1) -- (Z);
      \draw[<->] (X1) -- (Y);
      \draw[->, aside] (Y) -- (X2);
      \draw[<->, aside] (T) -- (X2);
    \end{tikzpicture}
    &
    \begin{tikzpicture}[graph, baseline=(current bounding box.center)]
      \node (T) at (0,0) {$T$};
      \node (Y) at (1,0) {$Y$};
      \node (Z) at (2,0) {$Z$};
      \node (X1) at (1.5,-1) {$X_1$};
      \node (X2) at (1,1) {$X_2$};
      \draw[<->] (T) -- (Y);
      \draw[->] (Y) -- (X1);
      \draw[->] (X1) -- (Z);
      \draw[<->, aside] (T) -- (X2);
      \draw[->, aside] (Z) -- (X2);
    \end{tikzpicture}
    &
    \begin{tikzpicture}[graph, baseline=(current bounding box.center)]
      \node (Z) at (0,0) {$Z$};
      \node (T1) at (1,0) {$T_1$};
      \node (T2) at (2,0) {$T_2$};
      \node (Y) at (3,0) {$Y$};
      \node (X1) at (0.5,-1) {$X_1$};
      \node (X2) at (2,-1) {$X_2$};
      \node (X3) at (2,1) {$X_3$};
      \draw[->] (Z) -- (X1);
      \draw[->] (X1) -- (T1);
      \draw[<->] (T1) -- (X2);
      \draw[->] (X2) -- (T2);
      \draw[<->] (X2) -- (Y);
      \draw[->, aside] (Y) -- (X3);
      \draw[<->, aside] (T1) -- (X3);
    \end{tikzpicture}
    \\[1mm]
    (a) & (b) & (c) & (d)
  \end{tabular}
  \caption{Four acyclic directed mixed graphs with extra nodes $X_1$,
  $X_2$, and $X_3$, whose projections onto the role nodes are the
  graphs (a)--(d) of \zcref{fig:failures}. The black edges form walks of
  the kinds (W1), (W2), (W3), and (W4), respectively.}
  \label{fig:walks}
  \alttext{Four panels with black and grey edges. Panel (a): T, Z, and
  Y in a row, X1 above between T and Z, and X2 below between Z and Y.
  Black directed edges point from X1 to T, from X1 to Z, and from Z to
  Y; grey directed edges point from Z to X2 and from Y to X2. Panel
  (b): T, Z, and Y in a row, X1 above Z, and X2 below Z. Black edges
  are bidirected between T and X1, directed from X1 to Z, and
  bidirected between X1 and Y; grey edges are directed from Y to X2,
  and bidirected between T and X2. Panel (c): T, Y, and Z in a row, X1
  above between Y and Z, and X2 below Y. Black edges are bidirected
  between T and Y, and directed from Y to X1 and from X1 to Z; grey
  edges are bidirected between T and X2, and directed from Z to X2.
  Panel (d): Z, T1, T2, and Y in a row, X1 above between Z and T1, X2
  above T2, and X3 below T2. Black edges are directed from Z to X1 and
  from X1 to T1, bidirected between T1 and X2, directed from X2 to T2,
  and bidirected between X2 and Y; grey edges are directed from Y to
  X3, and bidirected between T1 and X3. No other edges are present.}
\end{figure}
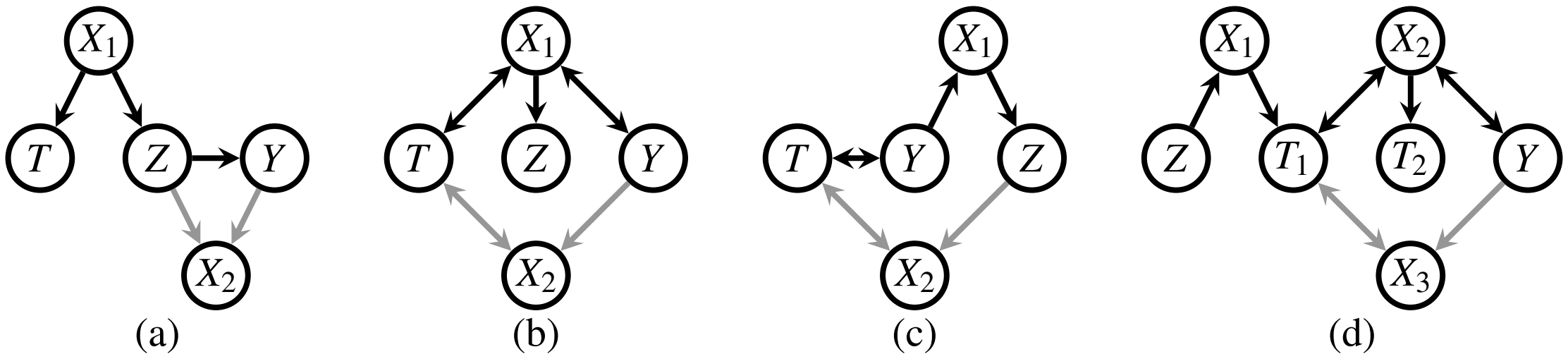

\begin{example}[Reading the walk conditions]\label{ex:walks}
The graphs of \zcref{fig:walks} have extra nodes, and their projections
$\Pi(\cG)$ are the graphs of \zcref{fig:failures}. So, by \zcref[S]{ex:failures}, they
violate only (N1), (N2), (N3), and (N4), respectively, and, by
\zcref[S]{prop:noniter-walks}, each of them contains a walk of the
corresponding kind, drawn in black, but no walk of the other
three kinds.
In (a), the walk $Y \leftarrow Z \leftarrow X_1 \to T$ is open, its only interior role
node is the mediator $Z$, and it ends with an arrowhead at $T$, so it
is of the kind (W1).
In (b), the walk $Y \leftrightarrow X_1 \to Z \leftarrow X_1 \leftrightarrow T$ passes through $X_1$
twice, as it goes from $X_1$ to the mediator $Z$ and back. Its only
collider is $Z$, so it is connecting given $Z$, and it is of the
kind (W2).
In (c), the piece $Y \leftrightarrow T$ ends with an arrowhead at $T$, and
$T \leftrightarrow Y \to X_1 \to Z$ is an open proper back-door walk from $T$ to
the mediator $Z$, so together they form the walk
$Y \leftrightarrow T \leftrightarrow Y \to X_1 \to Z$ of the kind (W3), which passes through
$Y$ twice.
In (d), the walk $Y \leftrightarrow X_2 \to T_2 \leftarrow X_2 \leftrightarrow T_1 \leftarrow X_1 \leftarrow Z$
passes through $X_2$ twice, as it goes from $X_2$ to the treatment
$T_2$ and back. Its colliders are the treatments $T_2$ and $T_1$, so
it is connecting given $T$, and it is of the kind (W4).
In all four graphs, the grey edges join two role nodes through an
extra node, such as $X_2$ in (a), that is a collider on every walk
that passes through it. So these edges yield no edge of $\Pi(\cG)$.
\end{example}

\paragraph{Graph searches with rule tables.}
We now recall the graph searches of
\citet[Section~3]{Wienobst2025}.
A search explores the walks of $\cG$ that start at given nodes,
extending them one edge at a time, and storing only their
state, not the walks themselves. The state of a walk
is a triple $(V, n, c)$ of its last node $V$, the neighbour-type
$n \in \{\to, \leftarrow, \leftrightarrow\}$, which is the type of its last edge, read
towards $V$ (so that $\to$ and $\leftrightarrow$ have an arrowhead at $V$
and $\leftarrow$ a tail), and a colour $c$. Colours are labels from a
finite set that record additional information,
such as whether the walk has passed a mediator.

A rule table says which moves the search may make. A move
extends a walk in state $(V, n, c)$ by an edge
between $V$ and a node $V'$, of type $n'$ read
from $V$ to $V'$, and gives the state $(V', n', c')$.
On the extended walk, $V$ is a collider if and only if
$n$ is $\to$ or $\leftrightarrow$ and $n'$ is $\leftarrow$ or $\leftrightarrow$,
so the neighbour-types tell colliders from non-colliders.
A rule, that is, a row of the table, lists neighbour-types
and colours for $n$ and $c$ in the columns \emph{current state},
and for $n'$ and $c'$ in the columns \emph{next state}, where the
entry \emph{any} lists all of them. In the column \emph{rule}, the row
gives a condition on whether $V$, written \emph{current},
and $V'$, written \emph{next}, lie in given sets.
Following \citet[Section~3.2]{Wienobst2025},
we number the rules of a table from the top.
Several rules may list the same move, and in
such cases the first of them decides it.
In particular, a rule with the condition \emph{false}
forbids the moves that it lists, even if a
later rule would allow them. A move that is
not listed by any rule is not allowed.

All triples $(V, n, c)$ and the allowed moves between them form a
directed graph, which \citet{Wienobst2025} call the
state-space graph.
Three lines above the table specify the search. The line \emph{Sets}
names the sets that the conditions refer to. The line \emph{Start} gives
the start states, that is, the nodes of a set, with a neighbour-type
and a colour. The line \emph{Return} lists the output states
by their neighbour-type and colour, where a colour alone stands
for all states of this colour, and \emph{any} for all states.
The search starts at the nodes of a given set, in
the start states of the table, computes the states that are reachable
from them in this graph, and reports the nodes of the reached states
that are output states. So it reports a node $V$ if
and only if $\cG$ contains a walk from a start node to $V$ that, with
suitable colours, starts in a start state, makes only allowed moves,
and ends in an output state; we say that the table accepts this walk.
As the numbers of neighbour-types, colours, and rules are fixed, the
state-space graph has size $O(p + m)$, so the search takes time
$O(p + m)$ \citep[Theorem~3]{Wienobst2025}.

\begin{example}[The rule table for $m$-separation]\label{ex:msep}
  Let $X$ and $S$ be disjoint sets of nodes, and consider the rule
  table in \zcref[S]{tab:msep}, which uses no colours, so its columns
  \emph{current} and \emph{next} give only neighbour-types.
  Rule 1 decides the moves
  at which the current node is a collider, and allows those at which
  it lies in $S$. Rule 2 lists all moves, but decides only those
  that rule~1 does not (at non-colliders), and allows those at
  which the current node lies outside $S$.
  With the start neighbour-type $\leftarrow$, the first move passes the start
  node as a non-collider, outside $S$. So the table accepts exactly
  the walks from $X$ that are connecting given $S$, and, as all
  states are output states (\emph{Return: any}),
  the search reports the last nodes
  of these walks. By \zcref[S]{lem:walks}, it thus reports a node
  $V \notin X \sqcup S$ if and only if $X \perp V \mid S$ fails,
  that is, the separation holds if and only if the search
  does not report any node.
\end{example}

\begin{table}[t]
  \centering
  \small
  \caption{The rule table of \citet[Figure~3]{Wienobst2025}
    for finding the nodes that are $m$-connected to a set $X$
    given a set $S$ disjoint from $X$.}
  \label{tab:msep}
  \smallskip
  \setlength{\tabcolsep}{9pt}
  \begin{tabular}{@{}r r r@{}}
    \multicolumn{3}{@{}l}{Sets: $X, S$} \\
    \multicolumn{3}{@{}l}{Start: $(X, \leftarrow)$} \\
    \multicolumn{3}{@{}l}{Return: any} \\[2pt]
    \toprule
    current & next & rule \\
    \midrule
    $\to, \leftrightarrow$ & $\leftarrow, \leftrightarrow$ & $\text{current} \in S$ \\
    any & any & $\text{current} \notin S$ \\
    \bottomrule
  \end{tabular}
\end{table}

\zcref[S]{prop:noniter-walks} restates the conditions of the non-iterative
criterion as conditions on walks of $\cG$: for all of them, the
condition fails if and only if $\cG$ contains a walk of the
corresponding kind. The rule tables of \zcref[S]{tab:rules} turn these
kinds of walks into rules for moving along a walk one edge
at a time, with two colours, \emph{before} and \emph{after}, that record
what the walk has passed so far. So a condition of the
non-iterative criterion fails if and only if the search with
its table, started at the outcomes, reports a treatment,
for (N1) and (N2), or a mediator, for (N3) and (N4).
The proof of the following theorem shows this by reading
off, for all four tables, the walks that the table accepts.

\begin{table}[tp]
  \centering
  \small
  \caption{The rule tables of the searches for conditions (N1) to (N4) of the
    non-iterative criterion.}
  \label{tab:rules}
  \smallskip
  \setlength{\tabcolsep}{9pt}
  \newcommand{\cur}{\text{current}}
  \newcommand{\nxt}{\text{next}}
  \newcommand{\headin}{$\to, \leftrightarrow$}
  \newcommand{\headout}{$\leftarrow, \leftrightarrow$}
  \newcommand{\ruletable}[3]{%
    \begin{tabular}{@{}r l r l r@{}}
      \multicolumn{5}{@{}l}{\emph{Condition (#1)}} \\[2pt]
      \multicolumn{5}{@{}l}{Sets: $T, Y, Z$} \\
      \multicolumn{5}{@{}l}{Start: $(Y, \leftarrow, \text{before})$} \\
      \multicolumn{5}{@{}l}{Return: #2} \\[2pt]
      \toprule
      \multicolumn{2}{c}{current state} & \multicolumn{2}{c}{next state} & \\
      \cmidrule(r){1-2}\cmidrule(lr){3-4}
      neighbour-type & colour & neighbour-type & colour & rule \\
      \midrule
      #3
      \bottomrule
    \end{tabular}\par}

  \ruletable{N1}{$(\to, \text{after}), (\leftrightarrow, \text{after})$}{
    \headin & any & \headout & any & false \\
    any & before & any & before & $\cur \notin T$ and $\nxt \notin Y \sqcup Z$ \\
    any & before & any & after & $\cur \notin T$ and $\nxt \in Z$ \\
    any & after & any & after & $\cur \notin T$ and $\nxt \notin Y$ \\
  }
  \medskip
  \ruletable{N2}{after, $(\leftarrow, \text{before})$}{
    \headin & any & \headout & after & $\cur \in Z$ and $\nxt \notin Y$ \\
    \headin & any & \headout & before & false \\
    any & before & any & before & $\cur \notin T \sqcup Z$ and $\nxt \notin Y$ \\
    any & after & any & after & $\cur \notin T \sqcup Z$ and $\nxt \notin Y$ \\
  }
  \medskip
  \ruletable{N3}{after}{
    \headin & before & \headout & after & $\cur \in T$ and $\nxt \notin T$ \\
    \headin & any & \headout & any & false \\
    any & before & any & before & $\cur \notin T$ and $\nxt \notin Y \sqcup Z$ \\
    any & after & any & after & $\nxt \notin T$ \\
  }
  \medskip
  \ruletable{N4}{after}{
    \headin & any & \headout & after & $\cur \in T$ and $\nxt \notin Y$ \\
    \headin & any & \headout & before & false \\
    any & before & any & before & $\cur \notin T \sqcup Z$ and $\nxt \notin Y$ \\
    any & after & any & after & $\cur \notin T \sqcup Z$ and $\nxt \notin Y$ \\
  }
\end{table}

\begin{theorem}[The non-iterative criterion in linear time]\label{thm:tables}
For all $i \in \{1,2\}$, condition (N$i$) holds if and only if
the search with the rule table for (N$i$) in \zcref[S]{tab:rules},
started at the outcomes, reports no treatment, and,
for all $i \in \{3,4\}$, condition (N$i$) holds
if and only if the search with the rule table for (N$i$),
started at the outcomes, reports no mediator.
So whether $Z$ satisfies the non-iterative criterion, and
hence whether $\phi_Z$ is identifying for
$Y \mid \doop(T)$ in $\cG$, can be decided in time $O(p+m)$.
\end{theorem}

\begin{proof}
Let $i \in \{1, 2, 3, 4\}$. By \zcref[S]{prop:noniter-walks}, (N$i$) fails if and
only if $\cG$ contains a walk of the kind (W$i$). The search for
(N$i$) reports the last nodes of the walks that its table in
\zcref[S]{tab:rules} accepts, so it suffices to show that the walks of
the kind (W$i$) are exactly the walks that this table accepts
and that end at a treatment if $i \in \{1,2\}$, or at a mediator,
if $i \in \{3,4\}$.

\paragraph{Condition (N1).} Rule~1 forbids colliders.
Rules~2 to~4 forbid leaving a treatment and moving to an outcome,
and they switch colour to \emph{after} exactly when the walk first
moves to a mediator. So the table accepts exactly the open
walks from an outcome whose interior role nodes are mediators,
coloured \emph{after} from their first mediator on. The output states,
$(\to, \textit{after})$ and $(\leftrightarrow, \textit{after})$,
require the colour \emph{after} and an arrowhead at the last node, so
the search reports a treatment if and only if $\cG$ contains a
walk of the kind (W1).

\paragraph{Condition (N2).} Rules~1 and~2 allow collider
moves only at mediators, and switch the colour to \emph{after}.
Rules~3 and~4 allow non-collider moves only at nodes outside
$T \sqcup Z$, and keep the colour. No rule allows moving
to an outcome. So the table accepts exactly the walks from
an outcome that are connecting given $Z$ and whose interior
role nodes are mediators, and such that a walk ends in colour
\emph{after} if and only if it has a collider, that is, an
interior mediator. The output states of colour \emph{after}
thus give the walks of
the kind (W2) that contain a mediator, and
the output state $(\leftarrow, \textit{before})$ gives
those that contain none and whose
last edge has a tail at a treatment.

\paragraph{Condition (N3).} Recall that a piece is a walk
of $\cG$ whose endpoints are role nodes and whose interior nodes
are extra nodes. The colour \emph{before} marks the piece of (W3),
and the colour \emph{after} the back-door walk. In colour \emph{before},
rule~3 allows non-collider moves only at nodes outside $T$
and only to nodes outside $Y \sqcup Z$, and rules~1 and~2 allow
collider moves only at treatments, where they switch the colour
to \emph{after} and forbid moving to a treatment. So a walk
reaches the colour \emph{after} only at the end of a piece
without collider from an outcome to a treatment $T_0$,
and it leaves $T_0$ by rule~1, with arrowheads at $T_0$ on
both edges. In colour \emph{after}, rule~2 forbids colliders,
and rule~4 forbids moving to a treatment but not to an
outcome, as the back-door walk of (W3) may pass through outcomes.
So the walks that the table accepts and that end in colour
\emph{after} are the pieces without collider from an outcome
to a treatment $T_0$ whose last edge has an arrowhead at $T_0$,
followed by an open proper back-door walk from $T_0$. The search
therefore reports a mediator if and only if $\cG$ contains
a walk of the kind (W3).

\paragraph{Condition (N4).} The table for (N4) is that for
(N2), with $T$ in place of $Z$ in rule~1 and only the output
states of colour \emph{after}. Analogously to (N2), it
accepts exactly the walks from an outcome that are connecting
given $T$ and whose interior role nodes are treatments, and
such a walk ends in colour \emph{after} if and only if it has
an interior treatment. So the search reports a mediator
if and only if $\cG$ contains a walk of the kind (W4).

By \citet[Theorem~3]{Wienobst2025},
the four searches take time $O(p+m)$, and so does checking
whether they report a treatment or a mediator. By \zcref[S]{thm:noniter},
$\phi_Z$ is identifying if and only if $Z$ satisfies the
non-iterative criterion, which concludes the proof of \zcref[S]{thm:tables}.
\end{proof}

\paragraph{The reduced criterion.} By \zcref[S]{thm:noniter} and \zcref[S]{cor:reduced},
the reductions of $Z$ satisfy the reduced criterion if and only
if $Z$ satisfies the non-iterative criterion. So the searches
of \zcref[S]{thm:tables} also decide the reduced criterion, in time
$O(p + m)$, without computing a reduction. The following result
shows that a reduction can be computed in polynomial time:
rules A and B are $m$-separations, which can be checked in
linear time with the rule table in \zcref[S]{tab:msep}, and computing a
reduction takes at most $|Z|$ removals.

\begin{proposition}[Computing a reduction in polynomial time]\label{prop:reduction-poly}
A reduction of $Z$ can be computed with at most $2|Z|+2$ searches
with the rule table for $m$-separation, in time $O((|Z|+1)(p+m))$.
\end{proposition}

\begin{proof}
We remove mediators one at a time by rule A or B, starting from
$M=Z$, until $M$ is irreducible. This takes at most $|Z|$ removals,
so we check the rules at most $|Z|+1$ times, and it suffices
to show that two searches find the mediators that the
rules remove from a fixed set $M$.

Let $Z_0 \in M$. By \zcref[S]{lem:walks}, rule A removes $Z_0$ if and only
if no walk from an outcome to $Z_0$ is connecting given
$T \sqcup (M \setminus \{Z_0\})$. This set changes with $Z_0$, but
we may replace it by $T \sqcup M$. Indeed, cutting a walk at
its first occurrence of $Z_0$ keeps its colliders and non-colliders
and leaves $Z_0$ only as its last node, so adding $Z_0$ to the
set does not affect whether the cut walk is connecting.
Rule A thus removes exactly the mediators of $M$ that the
search started at $Y$ with $S = T \sqcup M$ does not report,
and since a search reports all nodes it reaches, this one
search decides rule A for the mediators of $M$ at once.
Likewise, rule B removes exactly the mediators of $M$ that
the search started at $T$ with $S=M$ does not report.
Checking the rules at most $|Z|+1$ times thus takes
at most $2|Z|+2$ searches, and a search takes time $O(p+m)$ by
\citet[Theorem~3]{Wienobst2025},
which concludes the proof of \zcref[S]{prop:reduction-poly}.
\end{proof}

Checking (G1) and (G2) on the last set of this reduction takes
two more searches, in $\out{\cG}{T}$ and $\inn{\cG}{T}$, and, by
\zcref[S]{cor:reduced}, gives the verdict of the reduced criterion
for all reductions of $Z$.

\appsection{Finding a set of mediators}\label{app:finding}

We prove \zcref[S]{thm:finding}. Throughout,
$R \subseteq O \setminus (T \sqcup Y)$, $F$
is the set of nodes $V \in O \setminus (T \sqcup Y)$
such that $\{V\}$, in place of $Z$, violates (N1), (N3),
or (N4), and $Z_R = (\an(T \sqcup Y) \cap R) \setminus F$. As in \zcref[S]{app:cifly}, $p$ and $m$ are the numbers
of nodes and edges of $\cG$. We apply \zcref[S]{prop:noniter-walks} with sets
$M \subseteq O \setminus (T \sqcup Y)$ in place of $Z$, so that
the mediators are the nodes of $M$ and the role nodes those of
$T \sqcup Y \sqcup M$, and we then speak of walks of
the kind (W1)--(W4) for $M$. We call a walk of $\cG$ a $T$-headed
outcome walk if it goes from an outcome to a treatment, has no
collider and an arrowhead at the treatment, and has no treatment
or outcome as an interior node. The walks of the kind (W1) for $M$
are the $T$-headed outcome walks with an interior node in $M$.

\begin{lemma}[Forbidden nodes]\label{lem:forbidden}
The set $F$ has the following two properties:
\begin{enumerate}[label=(\alph*)]
  \item for all $M \subseteq O \setminus (T \sqcup Y)$, the set
    $M$ satisfies (N1), (N3), and (N4) in place of $Z$ if
    and only if $M \cap F = \emptyset$; and
  \item a node outside $T \sqcup Y$ lies in $F$ if and only if
    the search with the rule table for (N3) or that for (N4)
    in \zcref[S]{tab:rules}, with $\emptyset$ in place of $Z$, reports it.
\end{enumerate}
\end{lemma}

\begin{proof}
Recall that $F$ is the set of nodes $V \in O \setminus (T \sqcup Y)$
such that $\{V\}$ violates (N1), (N3), or (N4).
We describe $F$ through three sets that mirror the walks of the
kinds (W1), (W3), and (W4), but involve only $T$ and $Y$.
Let $F_1$ be the set of interior nodes of $T$-headed outcome walks,
$F_3$ the set of nodes $V \notin T \sqcup Y$ such that some
$T$-headed outcome walk followed by an open proper back-door walk ends at
$V$, and $F_4$ the set of nodes $V \notin T \sqcup Y$ such that
some walk from an outcome to $V$ is connecting given $T$, contains
a treatment, and has no outcome as an interior node.
We show that, for all $M \subseteq O \setminus (T \sqcup Y)$, the
set $M$ violates (N1), (N3), or (N4) if and only if it meets
$F_1 \cup F_3 \cup F_4$.
As a node $V$ lies in $F$ if and only if $\{V\}$ violates one of these
conditions, the case $M = \{V\}$ gives $F = F_1 \cup F_3 \cup F_4$,
and the claim is then (a).

Let $M \subseteq O \setminus (T \sqcup Y)$.
As the walks of the kind (W1) for $M$ are the $T$-headed outcome
walks with an interior node in $M$, \zcref[S]{prop:noniter-walks} shows that
$M$ violates (N1) if and only if it meets $F_1$.
It remains to show that, if $M \cap F_1 = \emptyset$, then $M$
violates (N3) if and only if it meets $F_3$, and (N4) if and only
if it meets $F_4$.
So suppose that no $T$-headed outcome walk has an interior node
in $M$.
Then the walks of the kind (W3) for $M$ are the walks in the
definition of $F_3$ that end in $M$, so $M$ violates (N3) if and
only if it meets $F_3$.
The walks of the kind (W4) for $M$ are those in the definition of
$F_4$ that end in $M$ and have no interior node in $M$, so, if $M$
violates (N4), it meets $F_4$.
Conversely, let $\omega$ be a walk in the definition of $F_4$ that
ends in $M$, and let $V$ be its first node in $M$.
If a treatment comes before $V$, the part of $\omega$ up to $V$ is
of the kind (W4) for $M$, so $M$ violates (N4).
Otherwise, $V$ comes before the first treatment $T_0$ of $\omega$.
As $\omega$ is connecting given $T$, its colliders are treatments,
and $T_0$ is one of them, so the part of $\omega$ up to $T_0$ is a
$T$-headed outcome walk with the interior node $V \in M$, which we
have excluded.

For (b), let $V$ be an interior node of a $T$-headed outcome walk
$\pi$ with treatment $T_0$.
As $\pi$ has no collider and an arrowhead at $T_0$, its only
treatment, the part of $\pi$ from $V$ to $T_0$, read backwards, is an
open proper back-door walk from $T_0$, so $\pi$ followed by it ends at $V$.
Hence $F_1 \subseteq F_3$, and $F = F_3 \cup F_4$.
As both $F_3$ and $F_4$ involve only $T$ and $Y$,
(b) runs the tables with
$\emptyset$ in place of $Z$, which leaves $T \sqcup Y$ as the only
role nodes.
Then a walk from an outcome to a treatment is a piece if and only
if it has no treatment or outcome as an interior node, and a walk
has only treatments as interior role nodes if and only if it has
no outcome as an interior node.
Hence, by the proof of \zcref[S]{thm:tables}, which reads off the walks that
each table accepts, the searches for (N3) and (N4) report, outside
$T \sqcup Y$, exactly the nodes of $F_3$ and $F_4$, respectively.
This concludes the proof of \zcref[S]{lem:forbidden}.
\end{proof}

\begin{lemma}[Ancestors suffice for (N2)]\label{lem:ancestors}
If some set $M \subseteq R \setminus F$ satisfies (N2) in place of $Z$,
then so does $Z_R$.
\end{lemma}

\begin{proof}
Recall that $Z_R = \an(T \sqcup Y) \cap (R \setminus F)$.
Suppose, for a contradiction, that $Z_R$ violates (N2), and let
$\omega$ be a walk of the kind (W2) for $Z_R$: it goes from an
outcome to a treatment, has no treatment or outcome as an interior
node, is connecting given $Z_R$, and contains a node of $Z_R$ or
ends with a tail at its treatment.
As $\omega$ is connecting given $Z_R$, its nodes in $Z_R$ are exactly
its colliders, so $\omega$ has a collider or ends with a tail at its
treatment.
We modify $\omega$ into a walk $\omega'$ of the kind (W2) for $M$.
Then $M$ does not satisfy (N2), which contradicts the premise.

We first show that the non-colliders of $\omega$ are not in $M$.
Let $V$ be one, follow $\omega$ from $V$ along an edge with a tail at
$V$, and continue in this direction up to the first collider or
endpoint of $\omega$.
The nodes reached are entered through an arrowhead, so $\omega$
leaves those that are non-colliders through a tail.
This gives a directed walk from $V$ to a collider of $\omega$, which
lies in $Z_R \subseteq \an(T \sqcup Y)$, or to an endpoint of
$\omega$, which lies in $T \sqcup Y$. So $V \in \an(T \sqcup Y)$.
As $V$ is a non-collider, $V \notin Z_R$, so $V \notin R \setminus F$,
and hence $V \notin M$, as $M \subseteq R \setminus F$.

Next, we construct $\omega'$.
Let $C_1, \dots, C_k$ be the colliders of $\omega$ outside $M$, in
their order along $\omega$.
For all $i \in \{1, \dots, k\}$, we have $C_i \in Z_R \subseteq
\an(T \sqcup Y)$ and $C_i \notin T \sqcup Y \sqcup M$, so
cutting a directed path from $C_i$ to $T \sqcup Y$ at its first
node in $T \sqcup Y \sqcup M$ gives a directed path $\delta_i$
with at least one edge, whose only node in $T \sqcup Y \sqcup M$
is its last node.
A path $\delta_i$ that ends in $M$ allows a detour from $C_i$ along
$\delta_i$ to its last node and back, which turns $C_i$ into a
non-collider and adds a new collider in $M$. A path $\delta_i$
that ends in $Y$ or in $T$ also allows us to turn $C_i$ into a
non-collider. If $\delta_i$ ends in $Y$, we replace the part of
$\omega$ before $C_i$ by $\delta_i$, read backwards, and if it ends in
$T$, the part after $C_i$ by $\delta_i$. We make these replacements
before the last collider $C_i$ whose path ends in $Y$ and after
the next collider whose path ends in $T$. If there is no such collider,
$\omega'$ keeps the corresponding end of $\omega$. Let $C_0$ and
$C_{k+1}$ be the first and last nodes of $\omega$, an outcome and
a treatment, and let $\delta_0$ and $\delta_{k+1}$ be the paths that
consist of these nodes alone.
Let $a$ be the largest index in $\{0, \dots, k\}$ such that $\delta_a$
ends in $Y$, and $b$ the smallest index in $\{a+1, \dots, k+1\}$ such
that $\delta_b$ ends in $T$. These indices exist, as $\delta_0$ ends in
$Y$ and $\delta_{k+1}$ ends in $T$.
For all $i$ with $a < i < b$, the path $\delta_i$ ends neither in $Y$,
by the choice of $a$, nor in $T$, by the choice of $b$, so it ends
in $M$.
Let $\omega'$ be the walk that follows $\delta_a$ backwards to $C_a$,
then $\omega$ from $C_a$ to $C_b$ with detours along
$\delta_{a+1}, \dots, \delta_{b-1}$, and then $\delta_b$.

We now show that $\omega'$ is of the kind (W2) for $M$.
It goes from an outcome to a treatment, namely the last nodes of
$\delta_a$ and $\delta_b$, and its interior nodes are of three kinds.
The nodes of the paths $\delta_i$ other than their last nodes lie
outside $T \sqcup Y \sqcup M$, by the choice of $\delta_i$, and
they are non-colliders, as $\omega'$ passes them along the directed
path $\delta_i$, and enters or leaves $C_i$ through the first edge of
$\delta_i$, which has a tail at $C_i$.
The last nodes of the detours lie in $M$, and they are colliders, as
a detour enters and leaves its last node through the same edge, which
has an arrowhead there.
The remaining interior nodes of $\omega'$ are interior nodes of
$\omega$, hence neither treatments nor outcomes, with the same two
edges as on $\omega$, so they are non-colliders of $\omega$, which are
not in $M$, or colliders of $\omega$ in $M$.
Hence no interior node of $\omega'$ is a treatment or an outcome, and
$\omega'$ is connecting given $M$.
So its nodes in $M$ are exactly its colliders, and it remains
to show that $\omega'$ has a collider or ends with a tail at its
treatment, that is, that it is not a $T$-headed outcome walk.
For all $V \in Z_R$, we have $V \notin F$, so $\{V\}$ satisfies (N1),
and hence, by \zcref[S]{prop:noniter-walks}, no $T$-headed outcome walk has $V$
as an interior node. If $a \geq 1$, then $C_a$ lies in $Z_R$ and is an
interior node of $\omega'$, so $\omega'$ is not a $T$-headed outcome
walk, and likewise if $b \leq k$, with $C_b$ in place of $C_a$. Otherwise,
$a=0$ and $b=k+1$, so $\omega'$ is $\omega$ with detours along
$\delta_1, \dots, \delta_k$. If $k \geq 1$, the last node of $\delta_1$
is a collider of $\omega'$, and if $k=0$, then $\omega'=\omega$, which
has a collider or ends with a tail at its treatment.
This concludes the proof of \zcref[S]{lem:ancestors}.
\end{proof}

\begin{proof}[of {\zcref[S]{thm:finding}}]
If $\phi_{Z_R}$ is identifying, then some subset of $R$, namely
$Z_R$, yields an identifying front-door formula.
Conversely, let $M \subseteq R$ be such that $\phi_M$ is
identifying for $Y \mid \doop(T)$ in $\cG$.
By \zcref[S]{thm:noniter}, with $M$ in place of $Z$, the set $M$ satisfies
the non-iterative criterion.
So $M \cap F = \emptyset$ by \zcref[S]{lem:forbidden}(a), and $M$ satisfies
(N2).
By \zcref[S]{lem:ancestors}, $Z_R$ satisfies (N2), and, as
$Z_R \cap F = \emptyset$, it satisfies (N1), (N3), and (N4) by
\zcref[S]{lem:forbidden}(a).
Hence, by \zcref[S]{thm:noniter}, $\phi_{Z_R}$ is identifying.

As for the running time, a search along the directed edges of
$\cG$, backwards from $T \sqcup Y$, gives $\an(T \sqcup Y)$, and,
by \zcref[S]{lem:forbidden}(b), two searches with rule tables give $F$, so
computing $Z_R$ takes time $O(p + m)$ \citep[Theorem~3]{Wienobst2025}.
By \zcref[S]{lem:forbidden}(a), $Z_R$ satisfies (N1), (N3), and (N4), so, by
\zcref[S]{thm:noniter}, $\phi_{Z_R}$ is identifying if and only if $Z_R$
satisfies (N2), which, by \zcref[S]{thm:tables}, one more search decides in
time $O(p + m)$.
This concludes the proof of \zcref[S]{thm:finding}.
\end{proof}

The set $Z_R$ can violate the generalized front-door criterion,
as the following example shows.

\begin{example}[The constructive set can violate (G1)]\label{ex:finding}
  In the graph $Z_2 \to T \to Z_1 \to Y$, with $R = \{Z_1, Z_2\}$, we
  have $F = \emptyset$ and $Z_R = R$, and $\phi_{Z_R}$ is
  identifying, but the proper back-door path $T \leftarrow Z_2$ violates
  (G1). Rule A, however, removes $Z_2$ from $Z_R$, and $\{Z_1\}$
  satisfies (G1) and (G2).
\end{example}

In general, if $\phi_{Z_R}$ is identifying, then, by
\zcref[S]{prop:sufficiency}, the last sets of all reductions of $Z_R$
satisfy the generalized front-door criterion, and
\zcref[S]{prop:reduction-poly} computes such a set in polynomial time.

\end{document}